\RequirePackage{fix-cm}
\documentclass[10pt,a4paper]{article}
\usepackage[a4paper, total={7in, 9in}]{geometry}

\usepackage[utf8]{inputenc} 
\usepackage[T1]{fontenc}
\usepackage[english]{babel}
\usepackage{lmodern}
\usepackage{microtype}
\usepackage{mathtools}
\usepackage{amsthm}
\usepackage{xcolor}
\usepackage{authblk}
\usepackage[numbers,square,sort&compress]{natbib}

\ifdefined\VulpesPreambleLoaded \fi
\def\VulpesPreambleLoaded{}

\usepackage{mathtools}
\mathtoolsset{showonlyrefs}   
\usepackage{amsthm}
\usepackage{mathrsfs}  
\DeclareFontFamily{U}{rsfs}{\skewchar\font127 }
\DeclareFontShape{U}{rsfs}{m}{n}{<-6> rsfs5 <6-8.5> rsfs7 <8.5-> rsfs10}{}

\usepackage{orcidlink}

\usepackage{empheq}
\usepackage{nicematrix}

\usepackage{float}
\usepackage{placeins}
\usepackage{subcaption}
\usepackage[export]{adjustbox}
\usepackage{overpic}
\usepackage{pdfpages}
\usepackage{comment}

\excludecomment{comment}
\usepackage{enumitem}
\usepackage[normalem]{ulem}
\usepackage{pifont}
\providecommand{\cmark}{\ding{51}}  
\newcolumntype{C}{>{\centering\arraybackslash}p{2.5cm}}
\graphicspath{{Images/}{logos/}{TEMPALTE_JNMA/JNMA_LaTeX_Template_for_Authors/logos/}}

\definecolor{codebg}{RGB}{247,247,247}
\definecolor{codegreen}{RGB}{0,128,0}
\definecolor{codeblue}{RGB}{0,0,200}
\definecolor{codegray}{RGB}{120,120,120}
\definecolor{mygreen}{RGB}{0,150,0}

\usepackage{algorithm}
\usepackage{algpseudocode}
\usepackage{listings}
\lstdefinestyle{cppstyle}{
    language=C++,
    backgroundcolor=\color{codebg},
    commentstyle=\color{codegreen},
    keywordstyle=\color{codeblue}\bfseries,
    numberstyle=\tiny\color{codegray},
    basicstyle=\ttfamily\footnotesize,
    breaklines=true,
    captionpos=b,
    numbers=left,
    numbersep=8pt,
    frame=single,
    rulecolor=\color{black!30},
    xleftmargin=15pt,
    framexleftmargin=15pt,
    showstringspaces=false,
    tabsize=2,
    escapeinside={(*}{*)}
}

\usepackage{tikz}
\usetikzlibrary{external}
\usetikzlibrary{patterns,tikzmark}
\usetikzlibrary{matrix,decorations.pathreplacing,calc}
\usetikzlibrary{arrows.meta,positioning,shapes.geometric}
\makeatletter
\let\vulpes@definecolor\definecolor
\def\definecolor#1#2#3{}
\usepackage{hf-tikz}
\let\definecolor\vulpes@definecolor
\makeatother
\definecolor{fancybrown}{rgb}{1,0.847,0.773}   
\definecolor{fancyviolet}{rgb}{0.773,0.478,0.773} 
\usepackage{pgfplots}
\pgfplotsset{compat=newest}
\usepgfplotslibrary{units}
\pgfkeys{/pgfplots/legend entry/.code=\addlegendentry{#1}}
\tikzset{font={\fontsize{15pt}{12}\selectfont}}
\usepackage{csvsimple}
\usepackage{siunitx}
\usepackage{lipsum}
\usepackage{xargs}
\usepackage[colorinlistoftodos,prependcaption]{todonotes}
\newcommandx{\unsure}[2][1=]{\todo[linecolor=red,backgroundcolor=red!25,bordercolor=red,#1]{#2}}
\newcommandx{\change}[2][1=]{\todo[linecolor=blue,backgroundcolor=blue!25,bordercolor=blue,#1]{#2}}
\newcommandx{\info}[2][1=]{\todo[linecolor=OliveGreen,backgroundcolor=OliveGreen!25,bordercolor=OliveGreen,#1]{#2}}
\newcommandx{\improvement}[2][1=]{\todo[linecolor=Plum,backgroundcolor=Plum!25,bordercolor=Plum,#1]{#2}}
\newcommandx{\thiswillnotshow}[2][1=]{\todo[disable,#1]{#2}}

\newcommand{\averagel}{\{\mkern-5mu\{}
\newcommand{\averager}{\}\mkern-5mu\}}
\newcommand{\tnorm}{|\mkern-2mu|\mkern-2mu|}
\newcommand{\jumpl}{[\![}
\newcommand{\jumpr}{]\!]}

\newcommand{\partition}{\mathcal{T}_h}
\newcommand{\facesinternal}{\mathcal{F}^\mathrm{I}_h}
\newcommand{\faces}{\mathcal{F}_h}

\newcommand{\facesboundary}{\mathcal{F}^\mathrm{B}_h}

\ExplSyntaxOn
\msg_new:nnn { cas } { unknown-key } { Opzione~sconosciuta~'#1'~ignorata }
\keys_define:nn { cas / tbl }
  {
    unknown .code:n =
      {
        \tl_if_blank:nTF {#1}
          { \tl_set_rescan:Nne \l_tbl_pos_tl { } { \l_keys_key_str } }
          { \msg_warning:nne { cas } { unknown-key } { \l_keys_key_str } }
      }
  }
\keys_define:nn { cas / fig }
  {
    unknown .code:n =
      {
        \tl_if_blank:nTF {#1}
          { \tl_set_rescan:Nne \l_fig_pos_tl { } { \l_keys_key_str } }
          { \msg_warning:nne { cas } { unknown-key } { \l_keys_key_str } }
      }
  }
\ExplSyntaxOff

\makeatletter
\AtBeginDocument{%
  \renewcommand*{\@fnsymbol}[1]{%
    \ifcase#1\or *\or *\or **\or ***\else\@ctrerr\fi}%
}
\makeatother

\makeatletter
\AddToHook{begindocument}[vulpes/lst-pre]{%
  \let\vulpes@lst@Key\lst@Key
  \long\def\lst@Key#1#2#3{}}
\AddToHook{begindocument}[vulpes/lst-post]{%
  \let\lst@Key\vulpes@lst@Key}
\DeclareHookRule{begindocument}{vulpes/lst-pre}{before}{dgruyter}
\DeclareHookRule{begindocument}{vulpes/lst-post}{after}{dgruyter}
\makeatother

\makeatletter
\providecommand*\plist@lstlisting{\lstlistingname\space}
\providecommand*\plist@algorithm{\algorithmname\space}
\makeatother
\usepackage{amsmath,amssymb}
\theoremstyle{plain}

\theoremstyle{definition}

\usepackage{booktabs}

\newcommand{\PA}[1]{\textcolor{black}{#1}}

\title{%
  \texttt{Vulpes}: a Flexible and Parallel Library for
  High-Order Discontinuous Polytopal Element Simulations%
}

\author[1]{Paola F. Antonietti\thanks{Corresponding author:
  \texttt{paola.antonietti@polimi.it}}}
\author[1]{Matteo Caldana}
\author[1]{Francesco Daniele}
\author[1]{Nicola De March}
\author[1]{Ivan Fumagalli}
\author[1]{Ilario Mazzieri}
\author[1]{Stefano Pagani}
\author[1,2]{Pedro S. Peixoto}
\author[1]{Francesco Rosnati}

\affil[1]{%
  MOX, Dipartimento di Matematica, Politecnico di Milano,
  Milano, Italy
}
\affil[2]{%
  Applied Mathematics, Universidade de S\~ao Paulo,
  S\~ao Paulo, Brazil
}

\date{\today}

\begin{document}

\maketitle

\begin{abstract}
\PA{The numerical simulation of mathematical models governed by partial
differential equations (PDEs) poses significant challenges, particularly
in the presence of complex geometries, heterogeneous coefficients, and/or
whenever high-order discretization strategies are required.}
We present \texttt{Vulpes}
(\textbf{V}ersatile and parallel comp\textbf{U}tational \textbf{L}ibrary
for high-order discontinuous \textbf{P}olytopal \textbf{E}lement
\textbf{S}imulation): a high-performance and scalable open-source
C\texttt{++} library for the numerical solution of PDEs using high-order
discontinuous Galerkin methods on general polytopal meshes. The
\texttt{Vulpes} library is designed with a strong emphasis on high-order
accuracy, geometric flexibility through (possibly agglomerated) polytopal
grids, and computational efficiency, exploiting parallel computing
strategies and optimized data structures to enable two- and
three-dimensional simulations on realistic domains.

In this work, we describe the overall structure of the \texttt{Vulpes}
library, illustrating the path from the mathematical formulation to the
numerical discretization and the corresponding code structure, providing a
detailed overview of the key algorithmic components and facilitating use
of the library.

The capabilities of the \texttt{Vulpes} library are shown through a suite
of numerical benchmarks covering stationary and time-dependent problems,
including scalar and vector-valued cases: the Poisson problem, the linear
advection equation, the nonlinear Fisher--Kolmogorov equation, and the
linear elasticity problem. For each test case, we verify and highlight the
PolyDG framework's main features: geometric flexibility, high-order
accuracy, and built-in scalability.
\end{abstract}



\section{Introduction}
\label{sec:introduction}
Mathematical modeling of engineering, biological, and physical phenomena often relies on partial differential equations (PDEs), and accurate numerical discretization techniques are essential for approximating solutions to these models. Simulations enable exploration of scenarios inaccessible to direct experimentation and, in some cases, provide predictive capabilities that directly impact engineering practice and scientific research.
In these contexts, the ability to represent heterogeneous material properties, irregular geometries, and sharp interfaces directly determines the numerical model's quality and reliability. These geometric challenges add to the intrinsic complexity of the underlying physics, which may involve nonlinearities, multiple coupled phenomena, and multiscale behavior, often leading to stiff problems with solutions that exhibit steep gradients or boundary layers. Together, these factors motivate the development of numerical frameworks that are geometrically flexible, computationally efficient, and scalable to large-scale three-dimensional simulations.\\

One natural strategy for handling geometrically complex domains without relying on excessively fine grids is to use polytopal meshes, whose elements are arbitrary polygons in two dimensions and polyhedra in three dimensions, and that can conform to irregular boundaries and material interfaces. Furthermore, polytopal meshes support a particularly powerful feature: mesh agglomeration, in which neighboring elements of a fine background mesh are merged into larger macro-elements, preserving the domain's geometric features while significantly reducing the number of degrees of freedom~\cite{ANTONIETTI2022_agglomeration_nn, ANTONIETTI2024_agglomeration_graph, magnet, FederCangianiHeltai2025, ANTONIETTI_et_al_2026}.
Over the last fifteen years, developing numerical methods that can handle general polygonal and polyhedral elements has been an active area of research. In this landscape, we mention the Virtual Element Method~\cite{beirao_vem_2013,beirao2014hitchhiker_vem, beirao2013virtual_linear_elasticity,beirao2016virtual_second_order}, together with recent neural-network-based variants such as the Neural Approximated Virtual Element Method~\cite{BERRONE2025lowest_order, BERRONE2025navem_elasticity}, the Mimetic Finite Difference method~\cite{BeiraoDaVeigaLipnikovManzini2014}, the Hybrid High-Order method~\cite{dipietro2014arbitrary, dipietro2015hybrid, dipietro2017hybrid}, Hybridizable Discontinuous Galerkin method~\cite{cockburn2008HDGsuperconvergent, cockburn2009HDGsecond_order}, and the high-order Discontinuous Galerkin method on polytopal grids (PolyDG)~\cite{ANTONIETTI_BREZZI_MARINI_2009, BASSI2012_agglomeration_dg, antonietti2013hp_DG, cangiani2014hp_DG, cangiani2016hp_DG, cangiani2022hp_DG}.
For a comprehensive overview, see, e.g., the monographs~\cite{BeiraoDaVeigaLipnikovManzini2014, CangianiDongGeorgoulisHouston2017, DiPietroDroniou2020, CicuttinErnPignet2021, AntoniettiBeiraoManzini2022, BeiraoBrezziMariniRusso2023}.\\

PolyDG methods are naturally well suited to general polytopal meshes, as they impose no continuity constraints across element interfaces and the local approximation space does not depend on element shape, making it inherently compatible with mesh agglomeration strategies (see, e.g.,~\cite{BASSI2012_agglomeration_dg, ANTONIETTI2022_agglomeration_nn, ANTONIETTI2024_agglomeration_graph, magnet, FederCangianiHeltai2025, ANTONIETTI_et_al_2026}), adaptive algorithms (see, e.g.,~\cite{CangianiDongGeorgoulis2023, BLEIMERSAGLIO_2025}), and agglomeration-driven multilevel solvers (see, e.g.,~\cite{antonietti2017multigrid, botti2017hmultigrid, antonietti2019vcycle,botti2019multilevel,antonietti2020schwarz,pan2022agglomeration}).
In addition, this framework offers several important advantages: support for high-order polynomial approximations, a natural treatment of steep wavefronts or discontinuous solutions, and an algebraic structure local to each mesh element, enabling distributed-memory parallel computing.
Other polytopal discretization approaches have also been developed to handle general polytopal meshes. \\

Despite the robustness of the mathematical framework, open-source, high-performance software implementing polytopal methods remains limited, particularly for three-dimensional problems. Existing software implementing polytopal methods includes: \texttt{Vem++}~\cite{dassi2026vem++}, \texttt{HArDCore}~\cite{droniou2019hardcore}, and \texttt{PolyDiM}~\cite{BERRONE2026polydim}, which implement VEM and HHO/HDG methods. We also mention \texttt{polyDEAL}~\cite{FederCangianiHeltai2025}, which aims to provide building blocks for the development of Polytopal Discontinuous Galerkin methods, using the third-party Finite Element library \texttt{deal.II}~\cite{arndt2021deal}. 
Recent advancements in \texttt{DUNE-FEM-DG}~\cite{dedner2017dune} include specific DG reconstruction operators to support polyhedral elements, although with restrictions on the admissible polynomial degree.  We also mention \texttt{FEniCS}/\texttt{FEniCSx}~\cite{alnaes2015Fenics,BarattaEtal2023}, \texttt{Firedrake}~\cite{FiredrakeUserManual}, \texttt{deal.II}~\cite{arndt2021deal},
\texttt{MFEM}~\cite{anderson2021mfem}, and \texttt{MOOSE}~\cite{permann2020moose} among existing software that implements Discontinuous Galerkin methods on tetrahedral/hexahedral grids, yet none of them support general polytopal elements.\\

In this work, we present \texttt{Vulpes}, an open-source, high-performance C\texttt{++} library for numerically solving PDEs using high-order PolyDG methods, designed having in mind modularity, arbitrary-order accuracy, computational efficiency, scalability. \texttt{Vulpes} supports simulations in both two and three space dimensions, exploits distributed-memory parallelism through \texttt{MPI} and leverages \texttt{PETSc}~\cite{petsc} for large-scale computations on complex geometries that are out of reach for serial implementations. 
The library addresses a set of physically relevant (linear and non-linear) model problems, providing numerical evidence of the expected convergence rates, and demonstrating the robustness of the method with respect to complex domains and heterogeneous coefficients. A related work is \texttt{lymph}~\cite{antonietti2025lymph}, an open-source MATLAB library for the PolyDG approximation of multi-physics differential problems that shares the same mathematical framework adopted in \texttt{Vulpes}. In fact, \texttt{Vulpes} can be regarded as a direct evolution of \texttt{lymph}, redesigned with a native C\texttt{++} implementation to prioritize computational efficiency, flexibility, and scalability; furthermore, \texttt{Vulpes} extends support for three-dimensional simulations and large-scale massively parallel computations.
To achieve scalability, especially for high-order approximations, \texttt{Vulpes} is designed to handle numerical integration over polytopal elements with particular care. Here, we consider both a standard sub-tessellation strategy~\cite{CangianiDongGeorgoulisHouston2017} and a quadrature-free approach~\cite{antonietti2018qfree}, the latter yielding significant gains in computational efficiency, especially on agglomerated and highly irregular grids. 
The capabilities of the \texttt{Vulpes} library are demonstrated through a suite of numerical benchmarks covering both stationary and time-dependent problems, with the latter integrated in time using suitable time-marching schemes. The proposed examples, ranging from linear steady-state and time-dependent advection problems to the nonlinear Fisher-Kolmogorov equation and the linear elasticity model, span a broad spectrum of problem prototypes and provide a solid foundation for future extensions to new physics and coupled multi-physics systems. \\

The remainder of this paper is organized as follows. Section~\ref{sec:math_model} introduces the mathematical framework underlying \texttt{Vulpes}, covering the PolyDG building blocks and the weak formulations of the model problems the library addresses.
Section~\ref{sec:meshes} presents the different mesh types supported and their main geometric properties.
Section~\ref{sec:vulpesLibrary} details the library overview and main building blocks, with particular attention to the core modules, spanning mesh management, finite element spaces and expressions, integration algorithms, and parallel implementation.
Finally, Section~\ref{sec:examples} presents a complete suite of numerical examples, demonstrating convergence properties and the method's geometric flexibility. The first example also assesses the library's parallel performance in strong and weak scaling settings, illustrating its computational performance.

\section{Mathematical models}
\label{sec:math_model}
This section introduces the PDE models the library addresses, including scalar and vector-valued formulations and stationary and time-dependent problems. This section presents both the mathematical ingredients underlying the PolyDG method and the discretization of each problem.

\subsection{Building blocks of the high-order polytopal discontinuous Galerkin method}

This section introduces the main building blocks of the Discontinuous Galerkin discretization method: the mesh assumptions, the discrete function spaces, and the trace operators used in the semidiscrete formulation. 
The symbol $\lesssim$ denotes the inequality $x \leq Cy$ for a positive constant $C$ independent of the discretization parameter (the mesh size and the polynomial approximation degree).

Let $\Omega \subset \mathbb{R}^d$, $d \in \{2, 3\}$, be a polytopic domain with boundary $\partial\Omega$; we introduce a polytopal subdivision $\partition$ of $\Omega$, where each element $K \in \partition$ is a polygon ($d=2$) or a polyhedron ($d=3$). The intersection of any two neighboring elements of $\partition$ defines an interior interface. When $ d=3$, each interface consists of a general polygon, which we assume may be decomposed into
a set of coplanar triangles. We collect all interior faces in $\facesinternal$, while boundary faces, which lie on $\partial\Omega$, are collected in $\facesboundary$. The complete set of faces is thus $\faces = \facesinternal \cup \facesboundary$. For simplicity, in this discussion we consider only fully Dirichlet boundary conditions; the treatment of mixed boundary conditions is standard in the DG framework and is supported in \texttt{Vulpes}. We also assume the mesh is uniformly \emph{polytopic-regular} in the sense of \citet{CangianiDongGeorgoulisHouston2017}. 
In particular, we stress that a \emph{polytopic-regular} mesh does not require any restriction on either the number of faces per element or their relative measure compared to the corresponding element's diameter. Specifically, the size of a face $F \subset \partial K$, $K \in \partition$, can be arbitrarily small compared to the diameter $h_K$, provided that it is possible to construct a simplex $S_F \subset K$ with base $F$ whose height is comparable to the diameter $h_K$ of $K$.\\

\noindent 
We next introduce the discretization spaces.
Let $\textit{p}_\ell : \partition \to \mathbb{N}_{\>0}$ be an element-wise polynomial function of degree $\ell$. The scalar and vector-valued discrete spaces are defined, respectively, as:
\begin{equation}
\label{dis_space}
    V_h^\ell = \left\{ v_h \in L^2(\Omega) \; : \; v_h\big|_{K} \in \mathcal{P}^{\ell_K}(K) \quad \forall K \in \mathcal{T}_h \right\}, \qquad \mathbf{V}_h^\ell = \left[V_h^\ell\right]^d,
\end{equation}
where $\mathcal{P}^{\ell_K}(K)$ denotes the space of polynomials of degree at most $\ell_K = \ell|_K$ on the mesh element $K$. Functions in $V_h^\ell$ and $\mathbf{V}_h^\ell$ are allowed to be discontinuous across element interfaces; the coupling between neighboring elements is instead enforced weakly through numerical fluxes defined on the internal faces of the mesh $\facesinternal$.\\



Next, we introduce average and jump operators on $\mathcal{F}_h$ for scalar-, vector-, and tensor-valued functions $q$, $\boldsymbol{\tau}$, $\mathbf{\Sigma}$, respectively~\cite{arnoldBrezziMarini2002DG}. For an interior face $F \in \facesinternal$ shared by two neighboring elements $K^+, K^- \in \partition$, we denote by $(\cdot)^\pm$ the trace on $F$ taken from within $K^\pm$, and by $\mathbf{n}^\pm$ the outward unit normal to $\partial K^\pm$ on $F$. On interior faces $F \in \facesinternal$, we fix the following notation:
\begin{equation}
\begin{aligned}
    \jumpl q \jumpr &= q^+\mathbf{n}^+ + q^-\mathbf{n}^-, &
    \jumpl \boldsymbol{\tau} \jumpr &= \boldsymbol{\tau}^+ \otimes \mathbf{n}^+ + \boldsymbol{\tau}^- \otimes \mathbf{n}^-, &
    \jumpl \boldsymbol{\tau} \jumpr_n &= \boldsymbol{\tau}^+ \cdot \mathbf{n}^+ + \boldsymbol{\tau}^- \cdot \mathbf{n}^-, \\[6pt]
    \averagel q \averager &= \frac{q^+ + q^-}{2}, &
    \averagel \boldsymbol{\tau} \averager &= \frac{\boldsymbol{\tau}^+ + \boldsymbol{\tau}^-}{2}, &
    \averagel \boldsymbol{\Sigma} \averager &= \frac{\boldsymbol{\Sigma}^+ + \boldsymbol{\Sigma}^-}{2},
\end{aligned}
\end{equation}
where $\boldsymbol{\tau} \otimes \mathbf{n} = \boldsymbol\tau\mathbf{n}^\text{T}$ denotes the outer product. On boundary faces $F \in \facesboundary$, the operators reduce to
\begin{equation}
    \jumpl q \jumpr = q\,\mathbf{n}, \quad \averagel q \averager = q, \quad 
    \jumpl \boldsymbol{\tau}
    \jumpr = \boldsymbol{\tau} \otimes \mathbf{n}, \quad 
    \averagel \boldsymbol{\tau} \averager = \boldsymbol{\tau}, \quad
    \jumpl \boldsymbol{\tau} \jumpr_n = \boldsymbol{\tau} \cdot \mathbf{n}, \quad
    \averagel \boldsymbol{\Sigma} \averager = \boldsymbol{\Sigma},
\end{equation}
where $\mathbf{n}$ is the outward unit normal to $\partial\Omega$ on $F$.

\subsection{Scalar model problem}
Let $(0, T]$ be a finite time interval. We consider the following nonlinear advection-diffusion-reaction problem: find 
$u : \Omega \times (0, T] \to \mathbb{R}$ such that
\begin{equation}
\label{eq:strong}
\begin{cases}
    \dfrac{\partial u}{\partial t} - \nabla \cdot (\mu \, \nabla u) + \nabla \cdot(\boldsymbol{\beta} u) + \alpha\, g(u) = f  
    & \text{in } \Omega \times (0, T], \\[8pt]
    u = g_D
    & \text{on } \partial\Omega \times (0, T], \\[4pt]
    u(\cdot, 0) = u_0 
    & \text{in } \Omega,
\end{cases}
\end{equation}
where $\mu \in L^\infty(\Omega)$, $\mu \geq 0$ is the diffusion coefficient, $\boldsymbol{\beta} : \Omega \times (0, T] \to \mathbb{R}^d$ is a given convective field, $\alpha \geq 0$ is a reaction  parameter, $g : \mathbb{R} \to \mathbb{R}$ is a non-linear reaction function, $f : \Omega \times (0, T] \to \mathbb{R}$ is a source term, $g_D : \partial\Omega \times (0, T] \to \mathbb{R}$ is the Dirichlet datum imposed on $\partial\Omega$, and $u_0 : \Omega \to \mathbb{R}$ is the initial condition. By an appropriate choice of the parameters $\mu$, $\boldsymbol{\beta}$, and $\alpha$, equation~\eqref{eq:strong} covers several physically relevant problems, which are detailed in Section~\ref{sec:examples}.

\subsubsection{Semidiscrete PolyDG formulation.}
\label{sec:poly_dg_scalar}
We introduce the following $L^2$ local inner products on an element $K \in \mathcal{T}_h$ and on a face $F \in \mathcal{F}_h$:
\begin{equation}
    (u, v)_{K} = \int_K u\, v \, dx, 
    \qquad
    (u, v)_{F} = \int_F u\, v \, ds,
\end{equation}
and adopt the shorthand notation
\begin{equation}
    \int_{\partition} u\, v \, dx = \sum_{K \in \partition} (u, v)_{K}, \qquad 
    \int_{\mathcal{F^*}} u\, v \, ds = \sum_{F \in \mathcal{F^*}} (u, v)_{F} \qquad
    \text{for } \mathcal{F^*} \in \{\faces, \facesinternal, \facesboundary\}.
\end{equation}

\noindent Given $u_h^0 \in V_h^\ell$ a suitable approximation of the initial datum $u_0$, the PolyDG semidiscrete formulation of problem~\eqref{eq:strong} reads as: 
find $u_h(t) \in V_h^\ell$ such that
\begin{equation}
\label{eq:semidis}
    \mathcal{M}(\dot{u}_h, v_h) + \mathcal{A}(u_h, v_h)  + \mathcal{B}(u_h, v_h) 
    + \mathcal{G}(u_h, v_h; w_h) = \mathcal{F}(v_h) \qquad \forall\, v_h \in V_h^\ell,
\end{equation}
where $\dot{u}_h = \partial u_h /\partial t$, for $t \in (0,T]$, and $w_h \in V_h^\ell$.
Main terms in~\eqref{eq:semidis} are discussed in detail below. The bilinear forms $\mathcal{A}$ and $\mathcal{B}$ account respectively for diffusion and advection, while $\mathcal{G}$ is a form encoding the nonlinear reaction term, which, for any fixed $w_h \in V_h^\ell$ becomes linear in $(u_h, v_h)$. The remaining forms are $\mathcal{M}$, the mass form, and $\mathcal{F}$, which collects the source term and the Dirichlet boundary contributions.
The mass and reaction forms consist only of volume integrals and introduce no face-dependent contribution, and read as: 
\begin{equation}
    \mathcal{M}(\dot{u}_h, v_h) 
    = \int_{\partition} \dot{u}_h\, v_h \, dx, \qquad
    \mathcal{G}(u_h, v_h; w_h) 
    = \int_{\partition} \alpha\, \tilde{g}(w_h)\, u_h\, v_h \, dx.
\end{equation}
where different choices of $w_h \in V_h^\ell$ and $\tilde{g} : \mathbb{R} \to \mathbb{R}$ correspond to different linearization strategies for the nonlinear term.
The diffusion and convection forms include both volume and face contributions, accounting for communication between adjacent elements through numerical fluxes. The diffusion form $\mathcal{A}$ is discretized via the Symmetric Interior Penalty (SIP) method:
\begin{equation}
\label{eq:Ah}
\begin{aligned}
    \mathcal{A}(u_h, v_h)
    &= \int_{\partition} \mu\,\nabla u_h \cdot \nabla v_h \, dx
     - \int_{\faces} \averagel \mu\nabla u_h \averager \cdot \jumpl v_h \jumpr \, ds \\
    &\quad - \int_{\faces} \averagel \mu\nabla v_h \averager \cdot \jumpl u_h \jumpr \, ds
     + \int_{\faces} \gamma_F\, \jumpl u_h \jumpr \cdot \jumpl v_h \jumpr \, ds,
\end{aligned}
\end{equation}
where the first term is the elementwise diffusion, the second and third are symmetric terms, and the last is the penalty term stabilizing the formulation. The penalty parameter $\gamma_F$: $F \rightarrow \mathbb{R}_+$ is defined in its general form~\cite{CangianiDongGeorgoulisHouston2017}, accounting for heterogeneous diffusion coefficients and element-wise varying polynomial degrees, as
\begin{equation}
\label{eq:penalty}
    \gamma_F(\mathbf{x}) = 
    \begin{cases}
        C_\gamma \displaystyle\max_{K \in \{K^+, K^-\}} 
        \left(\mu_K\,\dfrac{\ell_K^2}{h_K}\right)
        & \mathbf{x} \in F, \quad F \in \facesinternal, \\[10pt]
        C_\gamma\, \mu_K\,\dfrac{\ell_K^2}{h_K}
        & \mathbf{x} \in F, \quad F \in \facesboundary,
    \end{cases}
\end{equation}
with $C_\gamma > 0$ representing the penalty coefficient to be properly chosen, $\mu_K = \mu|_K$ the diffusion coefficient on element $K$, and $\ell_K$ the local polynomial degree. 
The convective form $\mathcal{B}$ is discretized via an upwind numerical 
flux~\cite{brezzi2004discontinuous}. Integrating by parts the advection 
term elementwise and replacing the boundary integral with the upwind flux 
yields
\begin{equation}
\label{eq:Bh}
    \mathcal{B}(u_h, v_h) 
    = -\int_{\partition} u_h\, \boldsymbol{\beta} \cdot \nabla v_h \, dx
     + \int_{\facesinternal} \averagel \boldsymbol{\beta} u_h \averager \cdot \jumpl v_h \jumpr \, ds
     + \frac{1}{2}\int_{\facesinternal} |\boldsymbol{\beta} \cdot \mathbf{n}| 
       \jumpl u_h \jumpr \cdot \jumpl v_h \jumpr \, ds.
\end{equation}
Formulation~\eqref{eq:Bh} does not include terms related to the boundary conditions and can be used as-is for periodic boundary conditions (see Section~\ref{sec:advection_example}, below). For other types of boundary conditions, the formulation is modified accordingly; for instance, with Dirichlet conditions, the upwind flux on the outflow boundary contributes to $\mathcal{B}$, while the Dirichlet datum $g_D$ on the inflow boundary gives an additional contribution to the right-hand side functional $\mathcal{F}$.
Different choices of numerical fluxes can be easily considered and incorporated within the same assembly framework.
Finally, the right-hand side $\mathcal{F}$ collects the source term and the Dirichlet boundary contributions arising from the SIP treatment of the condition $u = g_D$ on $\partial\Omega$:
\begin{equation}
\label{eq:F_h}
    \mathcal{F}(v_h) 
    = \int_{\partition} f\, v_h \, dx
    - \int_{\facesboundary} \mu\, \nabla v_h \cdot \mathbf{n}\, g_D \, ds
    + \int_{\facesboundary} \gamma_F\, g_D\, v_h \, ds,
\end{equation}
where the last two terms weakly enforce the Dirichlet condition, consistent with the SIP discretization of $\mathcal{A}$. Additional terms related to $\mathcal{B}$ can be introduced as discussed above.

\subsubsection{Fully discrete algebraic formulation}
Given a set of polynomial basis functions $\{\varphi_j\}_{j=1}^{N_h}$, with $N_h=\dim\{V_h^\ell\}$, the discrete solution $u_h \in V_h^\ell$ is represented as $u_h(\mathbf{x}, t) = \sum_{j=1}^{N_h} \text{U}_j(t)\, \varphi_j(\mathbf{x})$,
where $\mathbf{U}(t) = \{\text{U}_j(t)\}_{j=1}^{N_h}$ is the vector of time-dependent degrees of freedom. In \texttt{Vulpes}, we employ modal basis functions constructed from Legendre polynomials and extended to higher dimensions via tensor products; further details are provided in Section~\ref{sec:vulpesLibrary}. Substituting the discrete expansion into the semidiscrete formulation~\eqref{eq:semidis}, the weak formulation leads to the following algebraic system:
\begin{equation}
\label{eq:algebraic}
    \text{M}\,\dot{\mathbf{U}}(t) + \text{A}\,\mathbf{U}(t) 
    + \text{B}\,\mathbf{U}(t) + \text{G}(\mathbf{U}(t))\,\mathbf{U}(t) 
    = \text{F}(t),
\end{equation}
supplemented with the initial condition $\mathbf{U}_0$ that encodes the expansion coefficients of the projection of the initial condition onto the discrete space. The corresponding matrices and the right-hand side vector are defined as
\begin{equation*}
\begin{aligned}
    \left[\text{M}\right]_{i,j} &= \mathcal{M}(\varphi_j, \varphi_i), &\quad
    \left[\text{A}\right]_{i,j} &= \mathcal{A}(\varphi_j, \varphi_i), \\
    \left[\text{B}\right]_{i,j} &= \mathcal{B}(\varphi_j, \varphi_i), &\quad
    \left[\text{G}(\mathbf{U})\right]_{i,j} &= \mathcal{G}(\varphi_j, \varphi_i;\, u_h), \\
    \left[\text{F(t)}\right]_{i} &= \mathcal{F}(\varphi_i), &
\end{aligned}
\end{equation*}
for $i, j = 1, \ldots, N_h$.
The matrices $\text{A}$ and $\text{B}$ are assembled as sums of element and face contributions. To illustrate the assembly strategy, we detail the decomposition of $\text{A}$, associated with the diffusion operator:
\begin{equation}
\label{eq:Adecomp}
    \text{A} = \text{A}_\text{V} + \text{A}_\text{I} + \text{A}_\text{I}^\text{T} + \text{A}_\text{S},
\end{equation}
where the entries are defined as
\begin{equation}
\label{eq:matrices}
\begin{aligned}
    \left[\text{A}_\text{V}\right]_{i,j}  &= \int_{\partition} \mu\,\nabla\varphi_j \cdot \nabla\varphi_i \, dx, \\
    \left[\text{A}_\text{I}\right]_{i,j} &= -\int_{\faces} \averagel \mu\nabla\varphi_j \averager \cdot \jumpl \varphi_i \jumpr \, ds, \\
    \left[\text{A}_\text{S}\right]_{i,j} &= \int_{\faces} \gamma_F\, \jumpl \varphi_j \jumpr \cdot \jumpl \varphi_i \jumpr \, ds,
\end{aligned}
\end{equation}
for $i,j = 1,\ldots, N_h$, where $\text{A}_\text{I}^\text{T}$ denotes the transpose of {$\text{A}_\text{I}$}, consistent with the symmetry of the SIP formulation. The same assembly mechanism applies also to $\text{B}$. Implementation details specific to each physical problem are discussed in Section~\ref{sec:examples}.

The semidiscrete system~\eqref{eq:algebraic} is advanced in time using appropriate time-integration schemes. We use the second-order Crank-Nicolson scheme for diffusion problems, while we use an explicit fourth-order Runge-Kutta (RK4) scheme for the linear advection equation.

\subsection{Vector-valued model problem}
\label{sec:ela_strong_polyDG}

Here we illustrate the  PolyDG approximation of a linear elasticity problem, which serves as a representative example throughout the library. Specifically, we consider the following linear elasticity problem: find $\mathbf{u}: \Omega \to \mathbb{R}^d$ such that
\begin{equation}
\label{eq:strong_ela}
\begin{cases}
    -\nabla \cdot \boldsymbol{\sigma}(\mathbf{u}) = \mathbf{f} 
    & \text{in } \Omega, \\[4pt]
    \mathbf{u} = \mathbf{g}_D 
    & \text{on } \partial\Omega,
\end{cases}
\end{equation}
where $\mathbf{f}: \Omega \to \mathbb{R}^d$ is a given external force, $\mathbf{g}_D: \partial\Omega \to \mathbb{R}^d$ is the Dirichlet datum, and $\boldsymbol{\sigma}(\mathbf{u})$ is the Cauchy stress tensor, defined according to the classical isotropic linear elasticity constitutive law as
\begin{equation}
\label{eq:constitutive_law}
    \boldsymbol{\sigma}(\mathbf{u}) = 2\mu\,\boldsymbol{\varepsilon}(\mathbf{u}) 
    + \lambda\,\mathrm{tr}(\boldsymbol{\varepsilon}(\mathbf{u}))\,\mathbf{I},
\end{equation}
where $\boldsymbol{\varepsilon}(\mathbf{u}) = \frac{1}{2}(\nabla\mathbf{u} + 
\nabla\mathbf{u}^\text{T})$ is the symmetric gradient of $\mathbf{u}$, $\mathbf{I}$ is the identity tensor, and $\lambda, \mu \in L^\infty(\Omega)$, $\lambda \geq 0$ and $\mu \geq 0$ are the Lam\'e parameters.
The discretization of problem~\eqref{eq:strong_ela} follows the same PolyDG framework introduced in the scalar case, with the vector-valued discrete space $\mathbf{V}_h^\ell$ defined in~\eqref{dis_space}. The semidiscrete formulation reads: find $\mathbf{u}_h \in \mathbf{V}_h^\ell$ such that

\begin{equation}
\label{eq:semidis_ela}
    \mathscr{A}(\mathbf{u}_h, \mathbf{v}_h) = {\mathscr{F}}(\mathbf{v}_h)
    \qquad \forall\, \mathbf{v}_h \in \mathbf{V}_h^\ell,
\end{equation}
where the bilinear form $\mathscr{A}$ is discretized via the SIP method as
\begin{equation}
\label{eq:Ah_ela}
\begin{aligned}
    \mathscr{A}(\mathbf{u}_h, \mathbf{v}_h) 
    &= \int_{\partition} \boldsymbol{\sigma}(\mathbf{u}_h) : \boldsymbol{\varepsilon}(\mathbf{v}_h) \, dx \\
    &\quad - \int_{\faces} \averagel \boldsymbol{\sigma}(\mathbf{u}_h) \averager : \jumpl \mathbf{v}_h \jumpr \, ds
     - \int_{\faces} \averagel \boldsymbol{\sigma}(\mathbf{v}_h) \averager : \jumpl \mathbf{u}_h \jumpr \, ds
     + \int_{\faces} \gamma_F\, \jumpl \mathbf{u}_h \jumpr : \jumpl \mathbf{v}_h \jumpr \, ds,
\end{aligned}
\end{equation}
and $\mathscr{F}$ collects the body force and the Dirichlet boundary contributions:
\begin{equation}
    \mathscr{F}(\mathbf{v}_h) 
    = \int_{\partition} \mathbf{f} \cdot \mathbf{v}_h \, dx
    - \int_{\facesboundary} \boldsymbol{\sigma}(\mathbf{v}_h)\mathbf{n} \cdot \mathbf{g}_D \, ds + \int_{\facesboundary} \gamma_F\, \mathbf{g}_D \cdot \mathbf{v}_h \, ds.
\end{equation}
The penalty function for this problem is $\gamma_F$, as detailed in Section~\ref{sec:example_linear_ela} below.
By introducing the vector-valued basis functions $\{\boldsymbol{\varphi}_{j,s}\}$ for $\mathbf{V}_h^\ell$, defined as $\boldsymbol{\varphi}_{j,s} = \varphi_j \mathbf{e}_s$, for $j = 1, \ldots, N_h$ and $s = 1, \ldots, d$, where $\mathbf{e}_s$ denotes the $s$-th canonical basis vector of $\mathbb{R}^d$, the weak formulation~\eqref{eq:semidis_ela} leads to the following linear system: 
\begin{equation}
\label{eq:algebraic_ela}
    \text{A}\, \mathbf{U} = \text{F},
\end{equation}
whose assembly follows an analogous decomposition into element and face contributions described in the scalar case.
We note that the scalar and vector-valued problems presented are chosen purely as illustrative examples of the PolyDG framework underlying \texttt{Vulpes}: the library is designed to support and handle a broad range of scalar and vector-valued differential problems beyond those illustrated in this section.

\section{\texttt{VulPoly}: mesh generation, agglomeration and partitioning}
\label{sec:meshes}
\texttt{Vulpes} supports Cartesian, simplicial, and general polytopal meshes in two and three dimensions because the PolyDG approximation space~\eqref{dis_space} is defined element-wise using a bounding-box reference frame; see \cite{CangianiDongGeorgoulisHouston2017}. Meshes can be imported from file (\texttt{.vtk}/\texttt{.vtu}) or constructed internally through structured meshing, extrusion of two-dimensional meshes, or centroidal Voronoi tessellations. Suitable meshes can also be agglomerated into larger polytopal elements. Table~\ref{tab:meshes} summarizes the available mesh construction and import methods, with the features they support.

\begin{table}[!ht]
\caption{Mesh generation, import, and agglomeration capabilities of \texttt{Vulpes}.}
\label{tab:meshes}
\centering
\renewcommand{\arraystretch}{1.2}
\begin{tabular}{llcccc}
Source & Cell shapes & 2D & 3D & 2D periodic & MPI \\
\midrule
Structured box (built-in) & quad./tri., hex./tet. & \cmark & \cmark & \cmark & \cmark \\
Extrusion of a 2D mesh & prisms & & \cmark & & \cmark \\
\texttt{VulPoly} (centroidal Voronoi) & polygons, polyhedra & \cmark & \cmark & & \cmark \\
Read from file (\texttt{.vtk}/\texttt{.vtu}) & supported cell types & \cmark & \cmark & \cmark & \cmark \\
Agglomeration of the above & polytopes & \cmark & \cmark & & \cmark \\
\end{tabular}
\end{table}

For generating Voronoi-based polytopal meshes, \texttt{Vulpes} provides \texttt{VulPoly}, a C\texttt{++} re-implementation and extension of the \texttt{PolyMesher} methodology~\cite{talischi2012}. Computational domains are described implicitly through signed distance functions, which can be combined via geometric operations to construct composite geometries without explicitly parameterizing boundaries. The meshing process relies on centroidal Voronoi tessellation and Lloyd relaxation, with reflected generating points used to approximate domain boundaries. While preserving these fundamental ideas from \texttt{PolyMesher}, \texttt{VulPoly} employs \texttt{Voro++}~\cite{Rycroft2009Voro} as its Voronoi construction framework and extends the original two-dimensional MATLAB approach to three-dimensional polyhedral meshes. In the final meshing stage, it retains the two-dimensional short-edge collapsing procedure of \texttt{PolyMesher} and adds a boundary correction by projecting near-boundary vertices onto the domain boundary in both two and three dimensions.

The agglomeration strategies of \texttt{VulPoly} follow those introduced in \texttt{MAGNET}~\cite{magnet}, an open-source Python library for agglomerating two- and three-dimensional meshes using graph neural networks. 
A common interface gives access to three back-ends: $k$-means clustering, ParMETIS graph partitioning, and pre-trained graph neural networks (GNNs) that predict a bisection of the dual graph from its connectivity and geometric features. The $k$-means and ParMETIS algorithms support both direct $k$-way partitioning and recursive bisection, while GNNs only support the latter. GNN inference is performed natively in C\texttt{++} through LibTorch, the C\texttt{++} API of PyTorch~\cite{paszke2019pytorch}. For problems with heterogeneous parameters or data, regions identified by a cell tag (e.g., different materials) can be agglomerated independently, each with its own target size, so that agglomerates never cross region interfaces; a dedicated GNN model trained on heterogeneous features, based on \citet{ANTONIETTI2024_agglomeration_graph} and \citet{ANTONIETTI_et_al_2026}, is provided for this setting. An optional post-processing step ensures the connectivity of the resulting agglomerates.
For large-scale simulations, the \texttt{ParallelMesh} class partitions the global mesh on a root rank and distributes it across MPI ranks: each rank stores its owned elements along with the ghost elements owned by neighboring ranks, and builds local-to-global numbering maps for all mesh entities.

\section{The \texttt{Vulpes} library}
\label{sec:vulpesLibrary}
This section details the \texttt{Vulpes} library's structure, including its architectural organization and the key computational aspects underlying the PolyDG discretization. Specifically, we describe its modules, finite element space construction, assembly of volume and face integrals, the main algorithmic choices driving the library's efficiency, and its parallel execution. 

\subsection{Documentation, reproducibility, and licensing}
\label{sec:software_development}
The \texttt{Vulpes} repository provides installation instructions, executable examples, and a development container with a controlled build environment. An automated test suite verifies the main numerical components. API documentation is generated with Doxygen and available at \url{https://vulpeslib.github.io/index.html}.
The source code is publicly available at \url{https://github.com/vulpeslib/vulpes}.
The version accompanying this manuscript is archived on Zenodo at \url{https://doi.org/10.5281/zenodo.24977270}.
\texttt{Vulpes} is licensed under the GNU General Public License,version 3 or later (GPL-3.0-or-later). Third-party components retain their respective licenses. The use and redistribution of these components are subject to their individual licensing terms.

\subsection{Library overview}
\label{sebsec:overview}
In this section we describe the main design choices behind \texttt{Vulpes}, with an emphasis on computational efficiency and scalability. 
The library is designed around the substantially different computational requirements of local finite element operations and large-scale global linear algebra. Thus, it mainly relies on Eigen~\cite{eigenweb} for local dense matrix and vector operations, while PETSc~\cite{petsc} is used to assemble and solve large sparse linear systems. Distributed-memory parallelism is provided through MPI.

\begin{figure}[h]
    \centering
    \includegraphics[width=\textwidth]{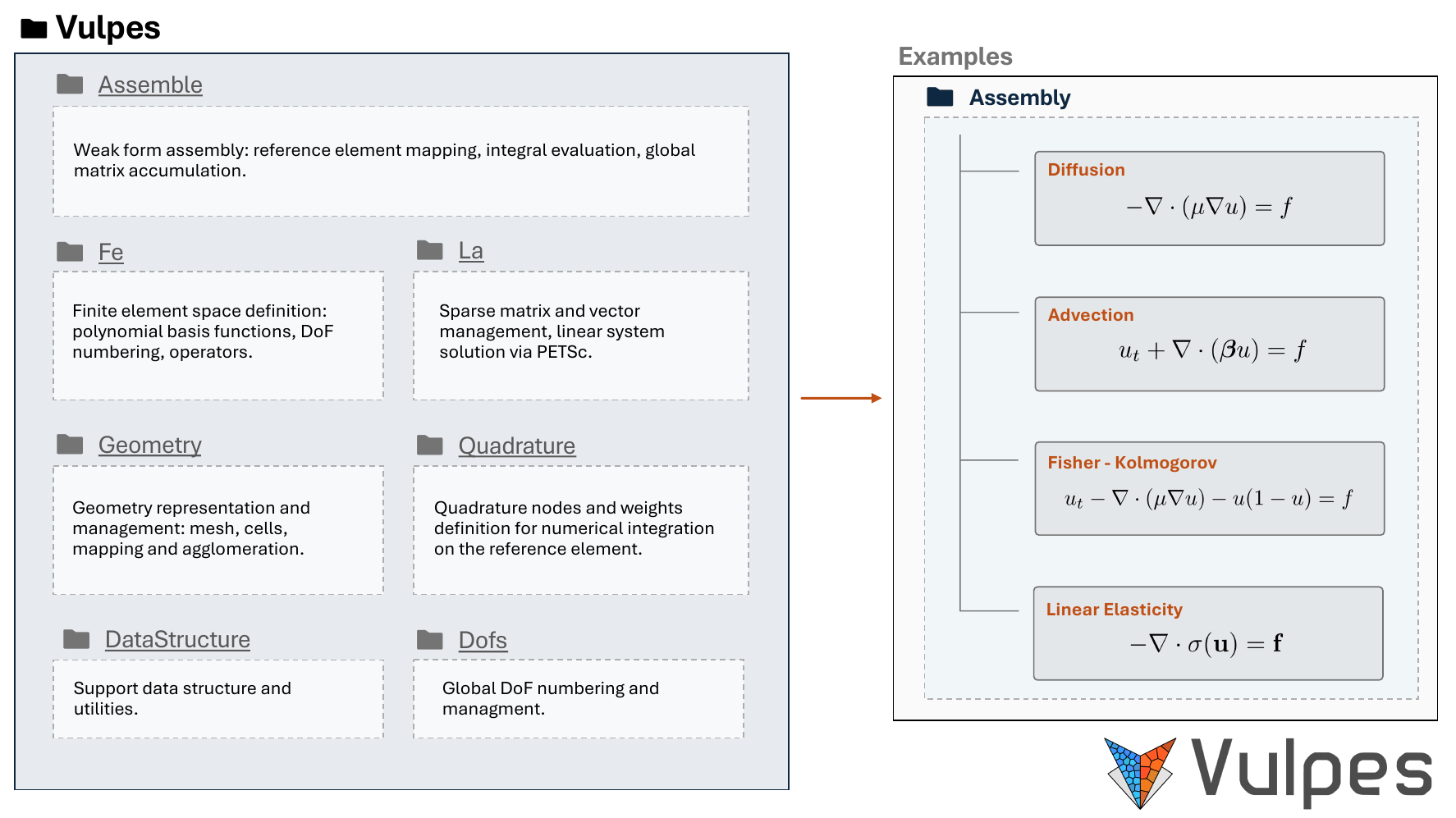}
    \caption{High-level overview of the \texttt{Vulpes} library structure and examples. The logo appears in the bottom-right corner.}
    \label{fig:vulpes_structure}
\end{figure}

The library's numerical core is organized into different modules; Figure~\ref{fig:vulpes_structure} shows a high-level overview of the structure. The library's key functionalities are collected in a directory named \textbf{Vulpes}, which represents the main building blocks of the PolyDG discretization. We also present \textbf{Examples}, which provide ready-to-use implementations of several differential problems. 
\noindent The main modules of the core are the following:
\begin{itemize}
    \item \texttt{Geometry} - This module constitutes the geometric backbone of the library, providing all the data structures and algorithms required to represent and manipulate polytopal meshes in two and three space dimensions. It stores vertex coordinates and cell connectivity and computes geometric quantities such as cell diameters, face normals, bounding boxes, geometric mappings, and the mesh dual graph. Mesh generation is supported for simple geometries with tetrahedral elements, and Voronoi tessellations can be generated via the \texttt{Voro++}~\cite{Rycroft2009Voro} library directly within \textbf{Vulpes}: see Section~\ref{sec:meshes} for further information on this and other mesh options. A key component is the \texttt{CartesianMapping} class, which implements the affine transformation between the physical element and the reference domain $[-1,1]^d$. The module also provides mesh agglomeration strategies, ranging from $k$-means partitioning and graph neural network-driven approaches to parallel graph partitioning with \texttt{PT-Scotch}~\cite{Pellegrini2012Scotch}. Finally, in \texttt{simplexify.hpp}, the subdivision of general polytopal elements into simplexes using the \texttt{Triangle}~\cite{shewchuk1996triangle} and \texttt{TetGen}~\cite{hang2015tetgen} libraries in two and three dimensions, respectively, provides the geometric foundation for the numerical integration strategy. Section~\ref{sec:meshes} provides more details.

    \item \texttt{Fe} - This module defines the finite element spaces, polynomial basis functions, and the symbolic expression framework for weak form operators. The finite element space is a modal discontinuous Galerkin space based on tensor products of orthogonal Legendre polynomials defined on the reference element $[-1,1]^d$, which is common to every element regardless of shape, so the basis needs to be defined only once for the entire mesh. The mathematical description is detailed in paragraph~\ref{sec:fe_spaces}.

    \item \texttt{Assemble} - This module is the computational core of \texttt{Vulpes}, responsible for evaluating volume and face integrals of the weak forms and accumulating the contributions into the global sparse structures. The \texttt{CellManager} class handles the overall cell geometry. In \texttt{integrator\_base.hpp} is provided the common assembly infrastructure, managing finite element expressions and local storage for bilinear and linear contributions, while \texttt{integrator\_simplexify.hpp} and \texttt{integrator\_qfree.hpp} extend the base integrator with, respectively, a sub-tessellation and a quadrature-free strategy for integration on general polytopal elements (see Section~\ref{sec:integration}). Utility functions for error norms, penalty expressions, and upwind fluxes are collected in \texttt{dg\_utils.hpp}.

    \item \texttt{La} - This module provides an interface to PETSc data structures for distributed sparse matrix and vector management, and for the parallel solution of the resulting linear systems. The \texttt{LinearSolver} class exposes a selection of Krylov subspace methods, paired with several preconditioners, which can reduce the number of iterations needed for convergence and help when solving large-scale problems. 

    \item \texttt{Quadrature} - This module provides quadrature rules for numerical integration in one, two, and three dimensions, managed in \texttt{qlibrary.hpp}: Gauss-Legendre and Gauss-Lobatto tensor-product rules (\texttt{gauss.hpp}), and simplex rules (\texttt{simplex.hpp}), the latter based on precomputed tabulated values~\cite{witherden2015rule_points,jaskowiec2020high_points}.

    \item \texttt{Polynomials}, \texttt{Dofs}, \texttt{DataStructure}, \texttt{PostProcessing}, and \texttt{Utils} - These auxiliary modules provide the supporting infrastructure of the library. \texttt{Polynomials} implements one- and multi-dimensional monomials and polynomials used to construct basis functions. \texttt{Dofs} handles local and global DoF numbering, mapping, and distribution. 
    \texttt{DataStructure} provides common data structures such as maps, tensors, and compressed row storage formats. \texttt{PostProcessing} offers utilities for error computation and convergence order estimation. Finally, \texttt{Utils} collects mathematical operations, I/O routines, profiling tools, and MPI communication wrappers.
    
\end{itemize}

The examples layer implements the differential problems described in Section~\ref{sec:examples}. Each example is organized into dedicated files for assembly and physical parameters, following a consistent, clear interface that lets users easily extend the library to new problems.

\subsection{Finite element spaces and expressions}
\label{sec:fe_spaces}
In \texttt{Vulpes}, the discrete space $V_h^\ell$ is defined as a modal discontinuous finite element space. On each element $K \in \mathcal{T}_h$, the local basis functions are constructed from the one-dimensional Legendre polynomials $\mathcal{L}_0, \mathcal{L}_1, \ldots, \mathcal{L}_\ell$, defined on the reference interval $[-1,1]$. In $d$ space dimensions, the local basis is obtained as the tensor product of these one-dimensional polynomials
\begin{equation}
\label{eq:basis}
    \varphi_i(\mathbf{x}) = \prod_{s=1}^d \mathcal{L}_{k_s^i}(x_s), \qquad i = 1, \ldots, \binom{\ell+d}{d}
\end{equation}
where each $k_s^i \geq 0$ for $s = 1, \ldots, d$ satisfies $\sum_{s=1}^d k_s^i \leq \ell$. Since the basis is modal, the expansion coefficients do not represent pointwise values of the solution, but rather coordinates with respect to the polynomial basis.
Thus, evaluating finite element functions in $V_h^\ell$ for assembly and visualization relies on evaluating the local basis functions at quadrature nodes. For vector-valued problems, the space $\mathbf{V}_h^\ell = [V_h^\ell]^d$ is obtained by componentwise extension of the scalar basis. This space provides the basis for the symbolic expression framework.

The weak formulations introduced in Section~\ref{sec:math_model} require assembling bilinear and linear forms built from trial and test functions, their derivatives, and problem-dependent data. To bridge the gap between the mathematical formulation and its implementation, \texttt{Vulpes} provides a symbolic expression framework that lets weak forms be written in code in a notation that closely mirrors their mathematical counterparts. Each term of a weak form, such as the volume, interior-average, and penalty contributions in~\eqref{eq:Ah}, is expressed as a separate symbolic expression, which can then be freely combined through algebraic and differential operators. The framework is built around the trial and test functions $u_h, v_h \in V_h^\ell$, which are defined for a given finite element space as shown in
Listing~\ref{lst:fe_basis}.
\begin{figure}[h]
\begin{lstlisting}[style=cppstyle, caption={Instantiating the finite element space and trial/test functions.}, label={lst:fe_basis}]
// Discrete space V_h^l on the reference domain
fe::FeSpaceModalLegendreDQ<dim> fe_space(order);
// Trial and test functions
fe::TrialFunction u(fe_space);   //u_h
fe::TestFunction v(fe_space);    //v_h
\end{lstlisting}
\end{figure}

Quantities not directly expressed in terms of the finite element basis, such as source terms, boundary data, or manufactured solutions, are incorporated through \texttt{fe::FeExpressionFunctionWrapper}, which caches the function provided by the user, evaluated once per cell at all quadrature points, together with a user-supplied approximation order used to select an accurate quadrature rule. Several other data expressions are available for more specific needs, such as cell-wise constants or projections of previously computed finite element functions. Together with the trial and test functions introduced above, these building blocks can be combined through a set of differential and algebraic operators to construct arbitrary weak forms; Table~\ref{tab:fe_expressions} summarizes the main operators available in \texttt{Vulpes} for this purpose, whose use is illustrated in detail through the examples of Section~\ref{sec:examples}.

\begin{table}[!ht]
\caption{Main operators available in \texttt{Vulpes} to construct finite element expressions.}
\label{tab:fe_expressions}
\centering
\setlength{\tabcolsep}{10pt}
\begin{tabular}{p{2.5cm} p{5.5cm}}
\textbf{Operator} & \textbf{Description} \\
\midrule
\texttt{fe::grad} & Gradient \\
\texttt{fe::symgrad} & Symmetric gradient \\
\texttt{fe::neigh} & Face trace from the neighboring element \\
\texttt{fe::normal} & Outward unit normal \\
\texttt{fe::inner} & Inner product between vectors/tensors \\
\texttt{+}, \texttt{-}, \texttt{*} & Sum, difference, and product of expressions \\
\end{tabular}
\end{table}

\subsection{Numerical integration}
\label{sec:integration}

\begin{figure}[h]
    \centering
    \includegraphics[width=0.7\textwidth]{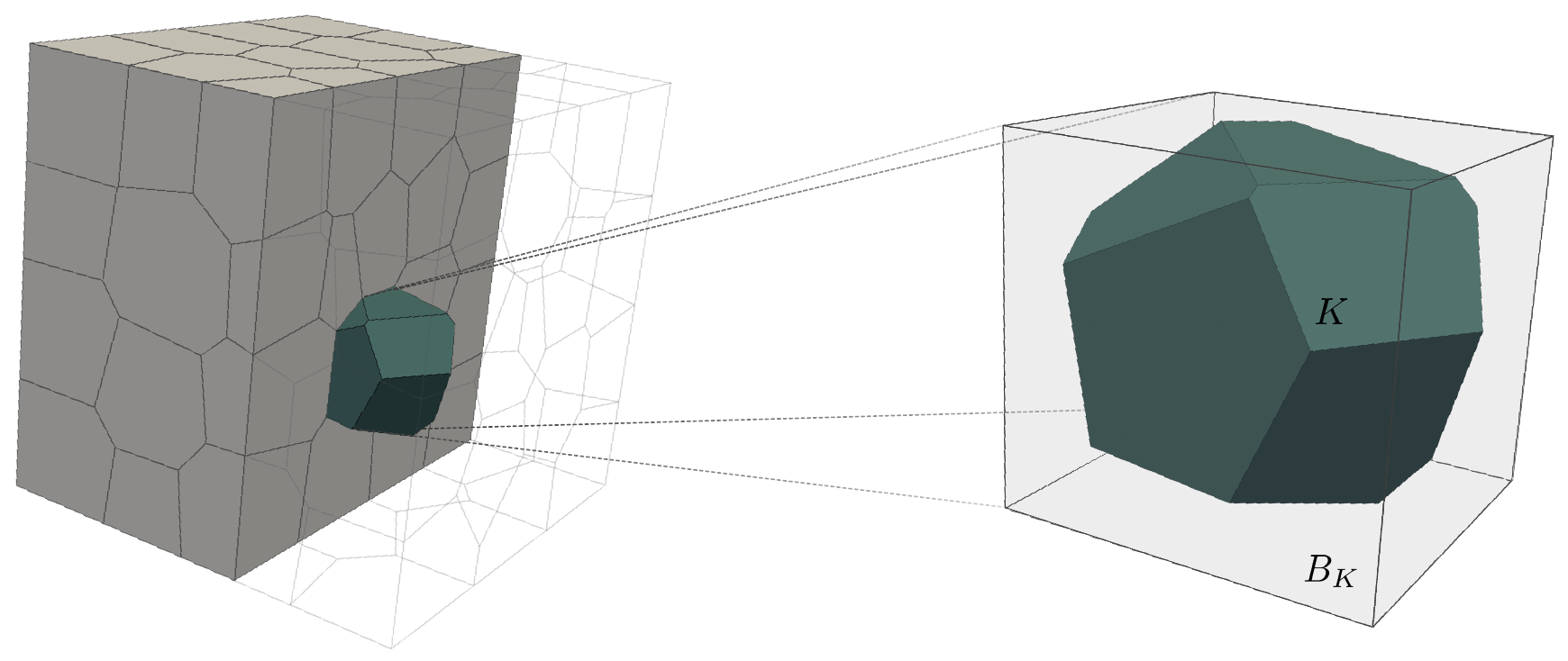}
    \caption{A polytopal mesh composed of general polytopal elements. An individual element $K$ is extracted, and the corresponding bounding box $B_K$ is constructed.}
    \label{fig:bounding_box}
\end{figure}

Assembling the algebraic system corresponding to the discrete problems introduced in Section \ref{sec:math_model} relies on numerically evaluating volume and face integrals over general polytopal elements. \texttt{Vulpes} provides two complementary integration strategies for this purpose: a sub-tessellation approach (\texttt{Simplexify}), based on splitting each element into simplices and applying standard Gaussian quadrature, and a quadrature-free approach (\texttt{QFree}~\cite{antonietti2018qfree}), which exploits the polynomial structure of the integrand.
Both strategies build on the observation that the local polynomial spaces of $V_h^\ell$ are defined in a fixed reference frame, namely the bounding box of each element (see Figure~\ref{fig:bounding_box}), rather than on the element's physical shape itself~\cite{CangianiDongGeorgoulisHouston2017}.
This allows \texttt{Vulpes} to reuse the same reference element and its tabulated quadrature nodes across the entire mesh, regardless of how irregular or varied the element shapes are: only the affine map to each simplex and to the element's bounding box needs to be recomputed, avoiding the construction of specific quadrature rules for each element.
The quadrature-free strategy, based on \citet{antonietti2018qfree}, avoids splitting each element into simplices and repeating a full quadrature loop over each, which can become computationally expensive, particularly for high polynomial orders or elements with many faces. The key idea is that, since the basis functions are polynomials, each one-dimensional Legendre factor can be expanded in monomials. Combining these expansions gives the monomial coefficients of $\varphi_i\varphi_j$, which are computed once on the reference element $[-1,1]^d$ and simply scaled on each element $K$ according to its bounding box, yielding
\begin{equation}
  \int_K \varphi_i\varphi_j \, d\mathbf{x}
  = \sum_{|\boldsymbol{\alpha}| \le 2\ell} c^{ij}_{\boldsymbol{\alpha}} \int_K \mathbf{x}^{\boldsymbol{\alpha}} \, d\mathbf{x},
\end{equation}
where $\mathbf{x}^{\boldsymbol{\alpha}} = \prod_{s=1}^d x_s^{\alpha_s}$ is the monomial with exponents
$\boldsymbol{\alpha} = (\alpha_1,\ldots,\alpha_d) \in \mathbb{N}_0^d$ and $|\boldsymbol{\alpha}| = \sum_{s=1}^d \alpha_s$. Consequently, any polynomial weak form reduces to a linear combination of integrals of monomials over $K$. Since a monomial is homogeneous, each such integral can be evaluated exactly by recursively applying the generalized Stokes' theorem, reducing the computation to integrals over the boundary of $K$, and then to its vertices. Accordingly, the integrals of monomials over each face follow the same recursion, with the only negligible additional cost being combining their evaluation with the weak-form coefficients on each face. All monomial integrals required on a given element are computed once and reused across every weak form, and polynomials that are repeated across matrix entries are identified and evaluated only once, further reducing computational cost. Because this decomposition relies on the integrand being polynomial, the approach applies only to polynomial weak forms: it cannot be used for expressions involving non-polynomial data, for which the sub-tessellation approach remains necessary. The resulting overall procedure for this efficient integration is summarized in Algorithm~\ref{alg:qfree}. 
\begin{algorithm}[h]
\caption{Quadrature-Free Assembly of a Weak Form on $\mathcal{T}_h$~\cite{antonietti2018qfree}}
\label{alg:qfree}
\begin{algorithmic}[1]
\State Expand each volume weak form into monomials on the reference element
\State Expand each face weak form into monomials; for terms coupling with a neighboring element, augment the monomials with auxiliary variables for the neighbor's affine map (lifting)
\State Factorize monomials sharing a common structure (\texttt{gatherLiftedMonomials})
\State Discard duplicate polynomials across local matrix entries (\texttt{buildLookupTables})
\For{every element $K \in \mathcal{T}_h$}
    \State Compute all monomial integrals on $K$ and its faces via recursive Stokes' theorem 
    \State Combine the volume monomial integrals with the corresponding coefficients, and accumulate into the local matrix (\texttt{integrateVolumeCell})
    \For{each face $F \subset \partial K$}
        \State Extract the neighboring element (\texttt{findCellNeigh})
        \State Compute the normal and the Nanson factor (\texttt{updateFaceNormalAndGetNanson})
        \State Evaluate the coefficients depending on the neighbor's affine map (\texttt{precomputeMonomialCoefsForFace})
        \State Combine the face monomial integrals with the corresponding coefficients, scaled by the Nanson factor, and accumulate into the local matrix (\texttt{integrateFaceCell})
    \EndFor
\EndFor
\State Assemble the global matrix from the local contributions of every $K \in \mathcal{T}_h$
\end{algorithmic}
\end{algorithm}
When the quadrature-free approach cannot be employed, \texttt{Vulpes} resorts to the sub-tessellation strategy, which is more general and can also treat non-polynomial integrands, as in the case of generic source terms and boundary conditions. In this case, the fixed bounding-box reference frame allows \texttt{Vulpes} to reuse the same reference element and its tabulated quadrature nodes across the entire mesh.
The sub-tessellation itself is delegated to \texttt{Triangle}~\cite{shewchuk1996triangle} in two dimensions and \texttt{TetGen}~\cite{hang2015tetgen} in three dimensions, which produce a constrained, quality-guaranteed subdivision of each element; elements that are already simplices are used directly, without invoking either library.  The resulting assembly procedure is 
detailed in Appendix~\ref{sec:simplexify}.

Listing~\ref{lst:assembly} shows the assembly loop for the Laplace example, further detailed in Section~\ref{sec:examples}, illustrating how the two integrators are combined when assembling a weak form. 
\begin{figure}[h]
\begin{lstlisting}[style=cppstyle, caption={Generic assembly loop, combining the \texttt{QFree} and \texttt{Simplexify} integrators.}, label={lst:assembly}]
auto wf_stiff = ... // stiffness form, polynomial, volume only
auto wf_IAn = ... // interior penalty coupling term, requires the neighboring cell
auto wf_F_dirichlet = ... // non-polynomial Dirichlet data
...
assemble::WeakFormIntegratorQFree int_qfree(
    mesh, cell_manager, std::tuple(&wf_stiff), std::tuple());
assemble::WeakFormIntegratorSimplexify int_smplx(
    mesh, cell_manager, std::tuple(&wf_F_dirichlet), std::tuple(&wf_IAn));
...
for (index_t cell_id = 0; cell_id < mesh.numCells(); ++cell_id) {
  int_qfree.integrate(cell_id);
  int_smplx.integrate(cell_id);
  const auto ii = dof_handler.getCellToDof()[cell_id];

  A.insertValues(int_qfree.getIntegral(&wf_stiff), ii, ii);
  ...
  rhs.insertValues(int_smplx.getIntegral(&wf_F_dirichlet), ii);

  // Coupling with neighboring cells across each face
  const auto n_neighs = mesh.getDualMap()[cell_id].size();
  for (index_t ni = 0; ni < n_neighs; ++ni) {
    const auto neigh_cell_id = mesh.getDualMap()[cell_id][ni];
    const auto iin = dof_handler.getCellToDof()[neigh_cell_id];
    A.insertValues(int_smplx.getIntegral(&wf_IAn, ni), iin, ii);
    ...
  }
}
\end{lstlisting}
\end{figure}

\subsection{Efficiency and design trade-offs}

A central design choice in \texttt{Vulpes} is implementing the finite element expressions introduced in Section~\ref{sec:fe_spaces} through C\texttt{++} expression templates. Each algebraic or differential operation applied to finite element expressions constructs a new C\texttt{++} type that encodes the types of its operands. By composing these operations, the complete weak form is therefore represented as a hierarchy of nested types that reproduces its mathematical structure at compile time. The assembly machinery uses this structure to determine properties of the weak form, including whether a contribution is linear or bilinear, its finite element space and block structure, the finite element quantities required for evaluation, and the polynomial order needed by the integration procedure. Because the structure of the weak form is known at compile time, the compiler and the assembly machinery can specialize its evaluation and eliminate decisions that would otherwise be taken at runtime. The resulting trade-off is longer compilation times and greater template and compiler complexity in exchange for lower runtime overhead during assembly.    \\

Likewise, geometric information is reused through the lazy construction and caching mechanisms of the \texttt{CellManager}; in particular, cell mappings and neighboring-cell data are computed only when required and subsequently reused, avoiding repeated geometrical operations during assembly at the cost of additional memory usage.\\

Distributed-memory parallelism is handled through MPI and PETSc. Cell and face contributions are computed locally and inserted into distributed PETSc matrices and vectors through the global DoF maps, while the distributed mesh provides the neighboring-cell information required across MPI partitions. Likewise, parallel output avoids gathering the complete solution on a single process: each rank writes its local \texttt{.vtu} file and rank zero generates the corresponding \texttt{.pvtu} descriptor.\\

The numerical integration strategy discussed in Section~\ref{sec:integration} is another important factor in computational efficiency. The relative performance of Simplexify and QFree approaches depends on the polynomial degree, geometric complexity of the elements, and structure of the weak forms. For Simplexify, the computational cost is primarily determined by the number of sub-simplices, the required quadrature points, and the evaluation of basis functions and their derivatives. In contrast, QFree's cost depends on the number of faces, the polynomial degree, and the algebraic complexity of the integrand form. QFree is generally more efficient, and the advantage increases with a higher polynomial degree and polytopal elements with many faces; this is particularly relevant for polytopal meshes with irregular and agglomerated elements, where sub-tessellation introduces many simplices. Linear forms whose integrand contains one discrete finite element field behave similarly to bilinear forms, whereas products of multiple discrete fields require increasingly expensive polynomial expansions in QFree, reducing the advantage. An additional advantage of QFree is that it pre-computes polynomial expressions once and reuses them across mesh elements, allowing the initial construction cost to be amortized over the assembly process. Overall, QFree offers computational advantages over Simplexify for polynomial weak forms, while Simplexify remains a complementary approach for non-polynomial integrands.\\

\begin{figure}[h!]
    \centering
    \includegraphics[width=0.95\linewidth]{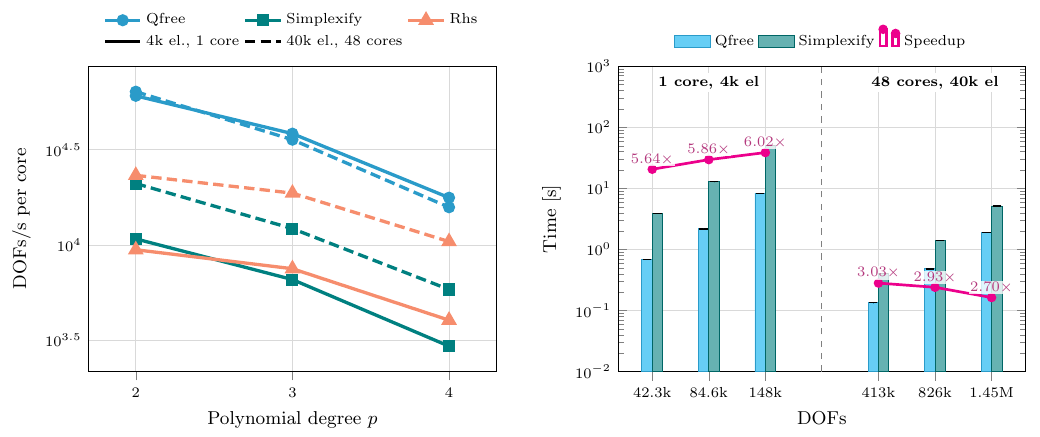}
    \caption{Throughput of Qfree and Simplexify algorithms for serial and single-node computations (left). Comparison of assembly times for both algorithms with $\ell = 4$ on meshes containing 4k and 40k elements.}  
    \label{fig:qfree_vs_simplexify}
\end{figure}

Figure~\ref{fig:qfree_vs_simplexify} compares QFree and Simplexify in two settings: an agglomerated mesh with 4230 elements on a single core, and an agglomerated mesh with 41313 elements on a full node (48 cores) of the Galileo100 supercomputer at CINECA. 

In both cases, the stiffness matrix~\eqref{eq:global_A} is assembled for $\ell=2,3,4$, while the forcing term is integrated with Simplexify using a quadrature of degree $\ell+3$. The left plot reports the throughput, measured as DOFs per second per core. The per-core throughput of Qfree is essentially the same on 1 and 48 cores. For both methods, throughput decreases with $\ell$ roughly as the inverse of the number of local DOFs, consistent with a per-element cost that grows quadratically with local DOFs. The right plot reports the wall-clock times: Qfree is $5.64$--$6.02\times$ faster than Simplexify on a single core and $2.70$--$3.03\times$ faster on the full node. The lower speedup on the node is not due to a loss of Qfree efficiency, but to Simplexify's higher per-core throughput. This might be due to the larger mesh, which has considerably fewer faces per element and is easier to partition. This reduces the cost of the face integrals and of the sub-tessellation, on which Simplexify relies more heavily than Qfree.

\section{Examples}
\label{sec:examples}
\begin{figure}[h!] 
    \centering
    \includegraphics[width=0.8\textwidth]{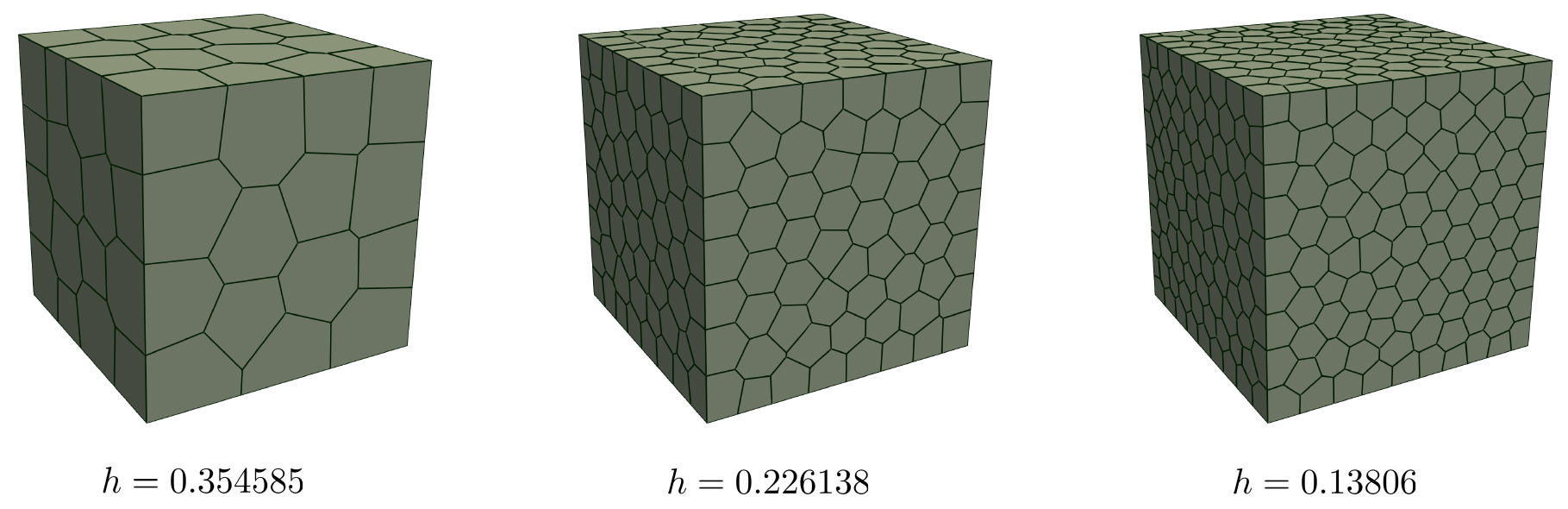}
    \caption{Examples of Voronoi polytopal meshes of the unit cube employed in the convergence tests, with decreasing mesh size $h$.}
    \label{fig:cubesvulpespoly}
\end{figure}

This section showcases \texttt{Vulpes} 's capabilities through a series of numerical experiments designed to test the library across a broad range of physics. The examples highlight key aspects of the PolyDG framework: high-order accuracy on smooth solutions, robustness on agglomerated and highly complex polytopal meshes, and flexibility with heterogeneous and anisotropic physical coefficients. For each problem, we report convergence results with respect to mesh refinement, which numerically verify the expected theoretical rates, and we highlight the method's geometric flexibility by running simulations on meshes that would be prohibitive for standard conforming discretizations. Figure~\ref {fig:cubesvulpespoly} shows an example of the polytopal discretization of the cube used for the convergence tests.
We start with a Poisson problem, then progressively increase complexity by adding a time-dependent evolution, then an advection problem, a non-linear reaction term, and finally a vector-valued formulation. 

\subsection{Diffusion problem}
\label{poisson_example}
From the general scalar model~\eqref{eq:strong}, we set $\boldsymbol{\beta} = 0$, $\alpha = 0$, and consider the stationary case, yielding: find $u : \Omega \to \mathbb{R}$ such that
\begin{equation}
    -\nabla \cdot (\mu \nabla u) = f \quad \text{in } \Omega, \qquad 
    u = g_D \quad \text{on } \partial\Omega.
    \label{eq:laplacian}
\end{equation}
The PolyDG discretization follows directly from the weak formulation introduced in Section~\ref{sec:poly_dg_scalar}, with only the diffusion form $\mathcal{A}$ and the right-hand side functional $\mathcal{F}$. The global stiffness matrix A is assembled according to the decomposition illustrated in~\eqref{eq:Adecomp}. We now detail the computations to translate the mathematical formulation into the corresponding code notation, focusing on how the face integrals in $\mathcal{A}$ are reformulated in a cell-wise fashion, as required by the assembly loop in \texttt{Vulpes}. We use the notation involving the basis functions introduced in~\ref{sec:fe_spaces}, so each contribution can be read as a single entry of the global matrix. The elementwise diffusion contribution reads as:
\begin{equation*}
    \left[\text{A}_\text{V}\right]_{i,j} = \sum_{K \in \partition} \int_{K} \mu\, \nabla \varphi_j \cdot \nabla \varphi_i \, dx.
\end{equation*}

\noindent We now address the face contributions in $\mathcal{A}$, starting from the two symmetric consistency terms in~\eqref{eq:Ah}. Since in \texttt{Vulpes} the assembly loop is over cells and their faces rather than over the global face set, these integrals must be rewritten in a cell-wise form. To simplify the notation, we denote a mesh element and its neighbor by $K^+$ and $K^-$, respectively, and adopt an analogous convention for the corresponding outward normal vectors.
Expanding the average and jump operators on an interior face $F$ shared by $K^+$ and $K^-$, using $\mathbf{n^+} = -\mathbf{n^-}$, and moving to the cell-wise sum, the following contributions can be defined:

\begin{equation}
    \left[\text{A}_{\text{IA}}\right]_{i,j}
    = - \sum_{\substack{F \in \faces \\ F \subseteq \partial K^+}} \int_{F} \frac{1}{2}\left(\mu \nabla \varphi_j^+ \cdot \mathbf{n}^+\right) \varphi_i^+ \, ds,
    \quad \quad
    \left[\text{A}_{\text{IAn}}\right]_{i,j} = - \sum_{\substack{F \in \faces \\ F \subseteq \partial K^+}} \int_{F} \frac{1}{2}(\mu\nabla \varphi_j^+ \cdot \mathbf{n^+})\, \varphi_i^{-} \, ds.
\end{equation}

Note that the full contribution of the consistency terms requires including the transpose counterparts, arising from the symmetrization of the bilinear form across faces. The stabilization contributions read

\begin{equation}
    \left[\text{A}_{\text{SA}}\right]_{i,j} = \sum_{\substack{F \in \faces \\ F \subseteq \partial K^+}} \int_{F} \gamma_F\, \varphi_j^+\, \varphi_i^+ \, ds, \quad \quad
    \left[\text{A}_{\text{SAn}}\right]_{i,j} = - \sum_{\substack{F \in \faces \\ F \subseteq \partial K^+}} \int_{F} \gamma_F\, \varphi_j^+\, \varphi_i^{-} \, ds,
\end{equation}
where $\gamma_F$ is the penalty parameter defined in~\eqref{eq:penalty}. The global stiffness matrix is finally obtained by summing all the contributions as follows

\begin{equation}
\label{eq:global_A}
    \left[\text{A}\right]_{i,j} = \left[\text{A}_\text{V}\right]_{i,j} + \left[\text{A}_{\text{IA}}\right]_{i,j} + \left[\text{A}_{\text{IA}}^\text{T}\right]_{i,j} + \left[\text{A}_{\text{SA}}\right]_{i,j} + \left[\text{A}_{\text{IAn}}\right]_{i,j} + \left[\text{A}_{\text{IAn}}^\text{T}\right]_{i,j} + \left[\text{A}_{\text{SAn}}\right]_{i,j}.
\end{equation}

All the weak forms are summarized in Table~\ref{tab:vulpes_weakforms}, and the corresponding matrices are assembled cellwise, looping over all elements $K \in \partition$ and, for each cell, over its neighboring elements to collect the cross-cell terms, with nested loops as illustrated in~\ref{lst:assembly}. The functional $\mathcal{F}$ collects two contributions: a volume source term and the enforcement of the Dirichlet boundary condition, arising from the SIP discretization of $\mathcal{A}$, as detailed in~\eqref{eq:F_h}.

\begin{table}[htbp]
\caption{Correspondence between the integral terms and their weak-form implementation in \texttt{Vulpes} for the diffusion problem. Here \texttt{fe::neigh(v)} denotes the test function on the neighboring element $K^-$, and \texttt{bc = -1/2} on interior faces, \texttt{bc = -1} on boundary faces.}
\label{tab:vulpes_weakforms}
\centering
\renewcommand{\arraystretch}{1.5}
\setlength{\tabcolsep}{8pt}
\begin{tabular}{@{\hspace{10pt}} l !{\vrule width 0.3pt} l @{\hspace{10pt}}}
\textbf{Term} & \textbf{\texttt{Vulpes} code} \\
\midrule
$\text{A}_\text{V}$        & \texttt{wf\_stiff = fe::inner(fe::grad(u), fe::grad(v))} \\
$\text{A}_{\text{IA}}$   & \texttt{wf\_IA = bc * fe::inner(n, fe::grad(u)) * v} \\
$\text{A}_{\text{IAn}}$  & \texttt{wf\_IAn = half * fe::inner(n, fe::grad(u)) * fe::neigh(v)} \\
$\text{A}_{\text{SA}}$   & \texttt{wf\_SA = gamma * u * v} \\
$\text{A}_{\text{SAn}}$  & \texttt{wf\_SAn = -(gamma * u * fe::neigh(v))} \\
\end{tabular}
\end{table}

\bigskip
\noindent Before analyzing the main results, we introduce the error norms used throughout this section. For a function $w \in V_h^\ell$, we define the $L^2$ and DG norms as
\begin{equation}
\label{eq:l2_dg_norms}
   \|w\|_{L^2(\Omega)} = \Big(\int_\Omega w^2\,dx\Big)^{1/2},
   \qquad
    \|w\|_{\mathrm{DG}}^2 = |w|_{H^1(\mathcal{T}_h)}^2 + \big\|\gamma_F^{1/2}[\![w]\!]\big\|_{L^2(\mathcal{F}_h)}^2,
\end{equation}
where the first term of the DG norm is the broken $H^1$ seminorm. We compute the error d in both norms for $w = u - u_h$. Under standard regularity assumptions on the exact solution, the PolyDG discretization satisfies the a priori error estimate \cite{CangianiDongGeorgoulisHouston2017},
\begin{equation}
\label{eq:lap_conv_estimate}
\tnorm u - u_h \tnorm_{\mathrm{DG}}^2 \lesssim
\sum_{k \in \mathcal{T}_h} \frac{h_k^{2(s_k-1)}}{\ell_k^{2(m_k-3/2)}}\, \|u\|_{H^{^{m_k}}(k)}^2,
\end{equation}
where $s_k = \min(\ell_k+1,\, m_k)$ for all $k \in \mathcal{T}_h$, $m_k > 0$ represents the local Sobolev regularity of the solution $u$, and $h_k$ is the diameter of the mesh element.

\subsubsection{Verification test: convergence study}

\begin{figure}[h]
    \centering
    \includegraphics[width=1\textwidth]{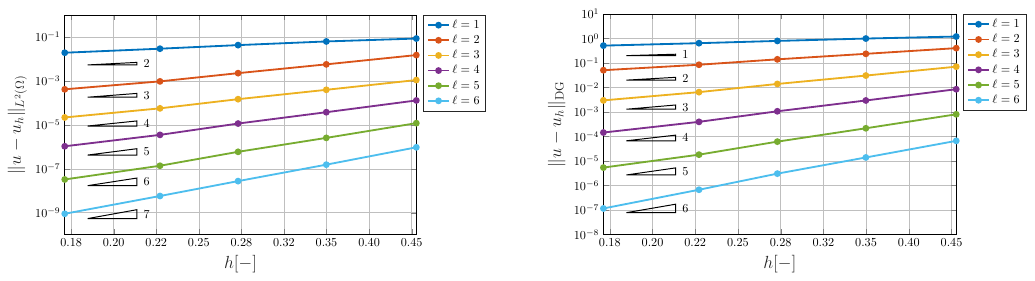}
    \caption{Computed errors in the $L^2$-norm (left) and DG-norm (right) versus the mesh-size $h$.}
    \label{fig:convergence_lap}
\end{figure}

In this section, we present the verification analysis, considering the cubic domain $\Omega = (0,1)^3$ and the exact solution $u(x,y,z) = \sin(\pi x)\sin(\pi y)\sin(\pi z)$. 
We set the diffusion coefficient to a constant, $\mu = 1$, and the penalty parameter to $C_{\gamma} = 10$, with the forcing term and Dirichlet data computed from the exact solution accordingly. The test is performed for polynomial degrees $\ell = 1,\dots,6$ on a sequence of successively refined polyhedral meshes with $h \approx 0.452,\, 0.355,\, 0.279,\, 0.226,\, 0.175$. The meshes are generated directly within \texttt{Vulpes} thanks to \texttt{VulPoly} (examples are shown in Figure~\ref{fig:cubesvulpespoly}). The convergence results are reported in Figure~\ref{fig:convergence_lap} and are in agreement with the theoretical estimate~\eqref{eq:lap_conv_estimate}: convergence of order $\ell$ for the error in the DG norm is verified; and we also observe a convergence order $\ell+1$ for the error in the $L^2$ norm.

\subsubsection{Scalability}
\label{sec:scalability}

In this section, we assess the parallel performance of both the assembly of the system matrix and the solution of the linear system, in both strong and weak scaling settings, for the problem defined in~\eqref{eq:laplacian}.

\begin{figure}[htbp]
    \centering
    \includegraphics[width=0.85\textwidth]{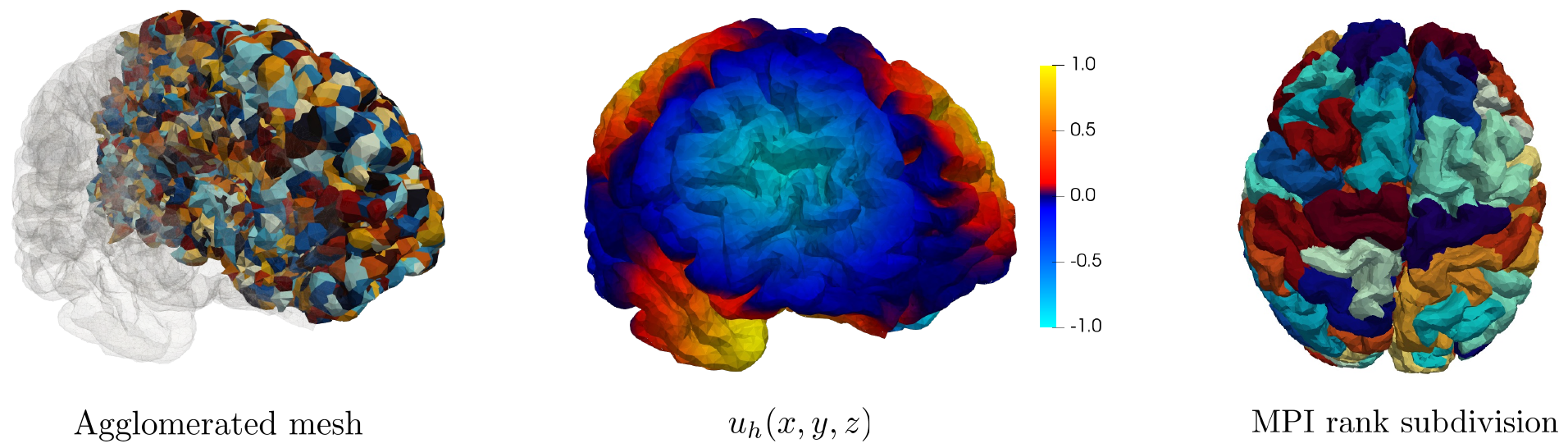}
    \caption{Example of an agglomerated mesh with 10\,094 cells (left), the solution computed during strong scaling (center), and the domain subdivisions for 48 MPI processes (right).}
    \label{fig:brain_combined}
\end{figure}

The tests were run on the Galileo100 cluster at CINECA, whose nodes feature two 24-core Intel Xeon Platinum 8276 processors (\SI{2.4}{GHz}, 48 cores and \SI{384}{GB} of RAM per node) connected via Mellanox InfiniBand 100GbE. Each node was fully populated (one MPI process per core) and allocated exclusively.

The baseline brain geometry is derived from the publicly available dataset of \citet{riseth2026brain}, with the manufactured exact solution, forcing term, and boundary data defined as in the previous test case. We use polynomial degree $\ell=4$ (35 degrees of freedom per cell), and the forcing term is integrated with degree $\ell+3$.

The linear system is solved with the conjugate gradient (CG) method, preconditioned by PETSc's smoothed aggregation algebraic multigrid (GAMG), with a relative tolerance of $10^{-8}$.

\begin{figure}
    \centering
    \includegraphics[width=0.95\linewidth]{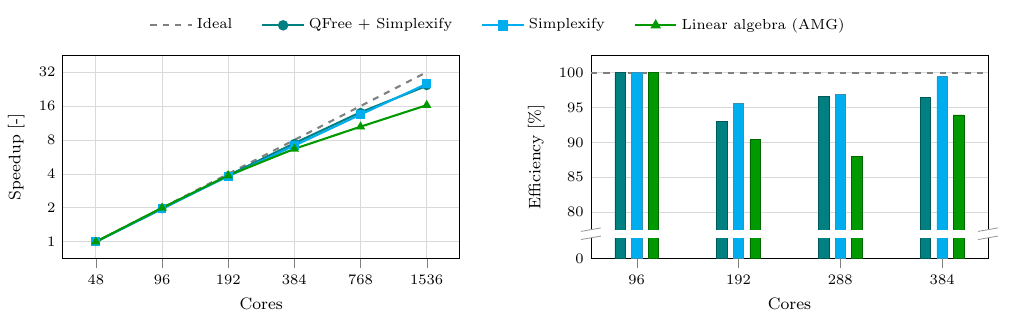}
    \caption{Strong scaling (left) and weak scaling (right) for the assembly of the stiffness matrix and forcing term, and for the linear algebra solver.}
    \label{fig:strong_and_weak_scaling}
\end{figure}

\paragraph*{Strong scaling.}
The polyhedral mesh is obtained by agglomerating a tetrahedral brain mesh of 316\,225 elements (see Figure~\ref{fig:brain_combined}). The resulting mesh has 41\,313 polyhedral cells (1\,445\,955 degrees of freedom) and is run on 48 to 1536 cores. The results are reported in Figure~\ref{fig:strong_and_weak_scaling} and Table~\ref{tab:strong_scaling}. The assembly scales well for both integrators even though at 1536 cores each process holds only about 27 cells. For the linear solver, the number of CG iterations does not depend on the number of cores (between 120 and 125). As a result, the solution phase scales almost ideally. The setup of the multigrid hierarchy decreases from about \SI{1.9}{s} on 48 cores to about \SI{0.7}{s} on 384 cores, but does not decrease further with more cores (about \SI{1}{s} on 1536 cores). However, this setup is performed only once, so its cost is amortized in the case of time dependent problems.

\begin{table}[!ht]
  \caption{Strong scaling on the brain mesh (41\,313 cells, $\ell=4$): assembly
  and linear solver wall times (GAMG setup and CG solution), with CG
  iterations in parentheses. Assembly excludes the communication of off-process
  entries.}
  \label{tab:strong_scaling}
  \centering
  \setlength{\tabcolsep}{12pt}
  \begin{tabular}{rrrrrr}
    & & \multicolumn{2}{c}{Assembly [s]} & \multicolumn{2}{c}{Linear solver [s]} \\
    \cmidrule(lr){3-4}\cmidrule(lr){5-6}
    Cores & DoFs/core & QFree & Simplexify & QFree & Simplexify \\
    \midrule
      48 & 30\,124 & 4.85 & 7.59 & 32.56 (121) & 33.28 (121) \\
      96 & 15\,062 & 2.47 & 3.84 & 16.57 (123) & 16.62 (121) \\
     192 &  7\,531 & 1.25 & 1.99 &  8.85 (121) &  8.60 (121) \\
     384 &  3\,766 & 0.65 & 1.06 &  4.76 (120) &  5.02 (125) \\
     768 &  1\,883 & 0.34 & 0.56 &  2.79 (121) &  3.05 (123) \\
    1536 &     941 & 0.20 & 0.30 &  1.78 (121) &  2.06 (121) \\
  \end{tabular}
\end{table}

\begin{figure}[h]
    \centering
    \includegraphics[width=0.95\linewidth]{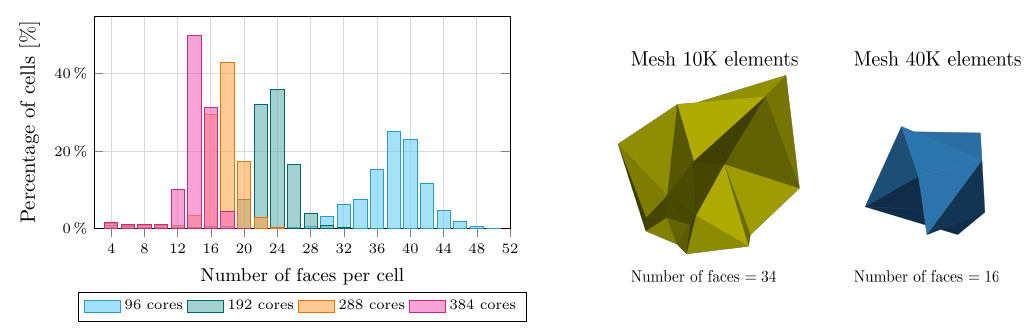}
    \caption{Face count distribution per cell across the weak scaling meshes (left), alongside sample elements extracted from coarser and finer meshes (right).}
    \label{fig:faces_element}
\end{figure}

\paragraph*{Weak scaling.}
The weak scaling test uses four meshes with $10\,094$, $20\,436$, $30\,918$, and $41\,313$ cells across $96$ to $384$ cores (keeping roughly $105$ cells per core), all agglomerated directly from the same fine tetrahedral brain geometry. Because each polyhedral cell boundary consists of triangular faces from that underlying fine mesh, coarser meshes have larger cells with more faces than finer ones (see Figure~\ref{fig:faces_element}).

After one warm-up run, each reported time is the median over three repetitions of the maximum time across all processes. Since the face count per cell changes across meshes, a fixed number of cells per process does not correspond to a uniform assembly workload. From $96$ to $384$ cores, the number of faces per process decreases by a factor of $2.6$, reducing the raw assembly time accordingly. Normalizing the assembly time by the number of triangular faces per process (Figure~\ref{fig:strong_and_weak_scaling}) removes this geometric effect and reveals the intrinsic scaling behavior: the normalized time remains constant within $6\%$ for both integrators, showing nearly ideal weak efficiency.

With about $3\,700$ degrees of freedom per process, the linear solver cost also stays nearly constant. Thanks to the coarse-grid correction from the algebraic multigrid preconditioner, CG iterations remain between $102$ and $117$, and the solution time between $3.8$ and $4.2$\,s.

\subsection{Advection problem}
\label{sec:advection_example}
This example addresses a time-dependent problem, governed by the pure advection equation. The strong formulation is retrieved from the general equation~\eqref{eq:strong} by setting $\mu = 0$ and $\alpha = 0$, and keeping the time derivative and the transport term, yielding: find $u : \Omega \times (0,T] \to \mathbb{R}$ such that
\begin{equation}
    \label{eq:strong_advection}
\begin{cases}
    \dfrac{\partial u}{\partial t} + \nabla \cdot(\boldsymbol{\beta} u) = f  & \text{in } \Omega \times (0,T], \\[5pt]
    u = u_0 & \text{in } \Omega \times \{0\},\\[5pt]
    + \text{ B.C.} & \text{in } \partial\Omega \times (0,T],
\end{cases}
\end{equation}
where $\boldsymbol{\beta} : \Omega \to \mathbb{R}^d$ is a given transport field, $f : \Omega\times(0,T] \to \mathbb{R}$ is a source term, and $u_0 : \Omega \to \mathbb{R}$ is the initial datum. We now detail how the convective form $\mathcal{B}$ in~\eqref{eq:Bh} is translated into the corresponding \texttt{Vulpes} symbolic notation. The volume term is represented by
\begin{equation}
\label{eq:advec_cell}
\left[\text{B}_\text{V}\right]_{i,j} = \sum_{K \in \partition} \int_{K} \varphi_j\,\boldsymbol{\beta}\cdot\nabla \varphi_i\,dx.
\end{equation}
\noindent The face contribution in $\mathcal{B}$ arises from $\{\!\{\boldsymbol\beta u_h\}\!\}\cdot[\![v_h]\!] + \tfrac12|\boldsymbol\beta\cdot\mathbf n|\,[\![u_h]\!]\cdot[\![v_h]\!]$. Denoting by $\beta_n = \boldsymbol\beta\cdot\mathbf n$ the normal component of the velocity and by $(\beta_n)_\pm = \tfrac12(\beta_n\pm|\beta_n|)$ its positive and negative parts, we introduce the upwind flux form as $\widehat{\beta_n u_h} = (\beta_n)_{_+} u_h^+ + (\beta_n)_{-} u_h^-$, so that
\begin{equation*}
\{\!\{\boldsymbol\beta u_h\}\!\}\cdot[\![v_h]\!] + \tfrac12|\boldsymbol\beta\cdot\mathbf n|\,[\![u_h]\!]\cdot[\![v_h]\!]
= (\beta_n)_{_+}\,u_h^+ v_h^+ - (\beta_n)_{_+}\,u_h^+ v_h^- + (\beta_n)_{_-}\,u_h^- v_h^+ - (\beta_n)_{_-}\,u_h^- v_h^-.
\end{equation*}
The four resulting terms populate the four different blocks of the global matrix. Essentially, since the cell-wise assembly loop visits both $K^+$ and $K^-$, each with its own outward normal, the same upwind rule applied locally on each cell reconstructs all four terms once the contributions of $K^+$ and $K^-$ are summed: when integrating over a general element $K^+$, the diagonal and neighbour contributions read as
\begin{equation}
\label{eq:advec_face}
    \left[\text{B}_{\text{F}}\right]_{i,j} = - \sum_{\substack{F \in \facesinternal \\ F \subseteq \partial K^+}} \int_{F} (\beta_n)_{_+}\, \varphi_j^+ \varphi_i^+\, ds, \quad \quad
    \left[\text{B}_{\text{Fn}}\right]_{i,j} = \sum_{\substack{F \in \facesinternal \\ F \subseteq \partial K^+}} \int_{F}  (\beta_n)_{_+}\, \varphi_j^+ \varphi_i^-\, ds.
\end{equation}
The same two expressions are evaluated again when the loop reaches $K^-$ using its own outward normal, thereby recovering the remaining two contributions. No special treatment is therefore required for interior faces, since it suffices to evaluate the upwind coefficient at the face quadrature points using the locally owned normal. Since the code moves the advection form to the right-hand side, as required by the explicit RK4 scheme, these terms correspond to $-\mathcal{B}$. We summarize all symbolic expressions in Table~\ref{tab:vulpes_weakforms_advec} and report a convergence study with a constant transport field in Appendix~\ref{app:conver_adv}.
\begin{table}[htbp]
\caption{Correspondence between the integral terms and their weak form implementation in \texttt{Vulpes} for the advection problem.}
\label{tab:vulpes_weakforms_advec}
\centering
\renewcommand{\arraystretch}{1.5}
\setlength{\tabcolsep}{8pt}
\begin{tabular}{@{\hspace{10pt}} l !{\vrule width 0.3pt} l @{\hspace{10pt}}}
\textbf{Term} & \textbf{\texttt{Vulpes} code} \\
\midrule
$\text{B}_\text{V}$   & \texttt{wf\_advec\_cell = u * fe::inner(velocity, fe::grad(v))} \\
$\text{B}_{\text{F}}$  & \texttt{wf\_advec\_face\_diag = -upwind * u * v} \\
$\text{B}_{\text{Fn}}$ & \texttt{wf\_advec\_face\_neigh = upwind * u * fe::neigh(v)} \\
\end{tabular}
\end{table}

\subsubsection{Cellular flow with constant drift on periodic mesh }
\label{sec:cellular_flow}

\begin{figure}[h]
    \centering
    \includegraphics[width=1\textwidth]{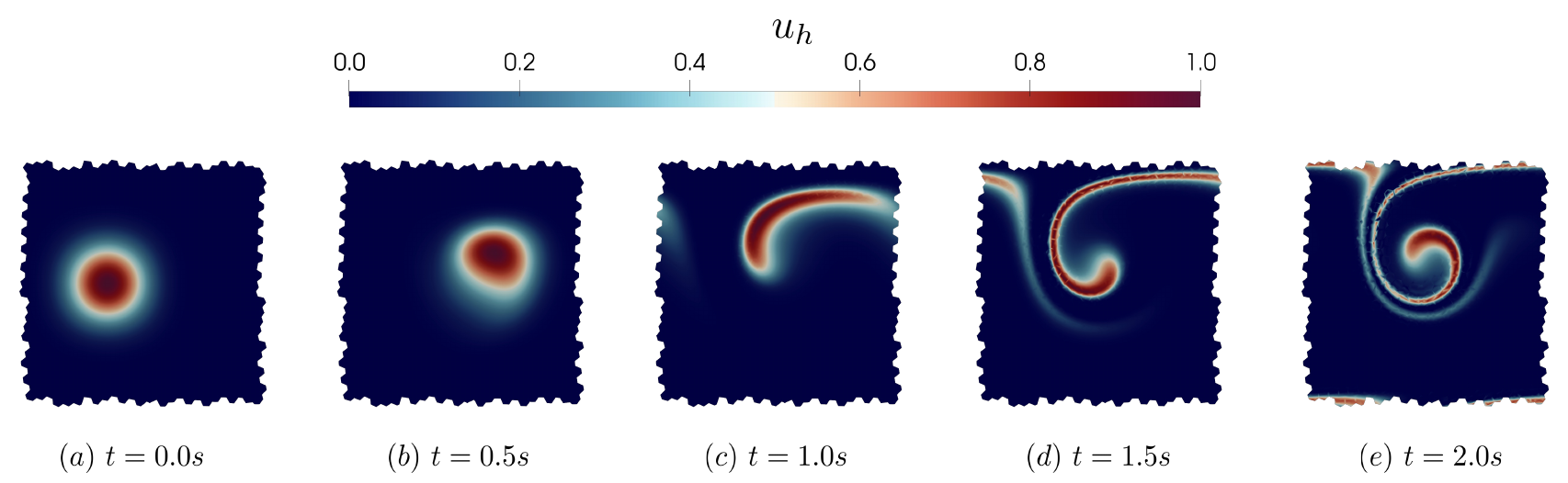}
    \caption{Cellular flow: snapshots of the numerical solution $u_h$ on a Voronoi mesh with 1280 polytopes, with $\ell = 4$, at $t = 0, 0.5, 1, 1.5, 2$.}
    \label{fig:sim_advection}
\end{figure}

We solve problem~\eqref{eq:strong_advection} on $\Omega = (0,1)^2$ with periodic boundary conditions and $f = 0$, starting from the smooth periodic pulse
\begin{equation}
    \label{eq:advec_pulse}
    u_0(\mathbf{x}) = [\cos\!\big(\pi(x - x_c)\big)]^8\,[\cos\!\big(\pi(y - y_c)\big)]^8,
\end{equation}
centered at $\mathbf{x}_c = (x_c, y_c)$. In the simulations, the semi-discrete system~\eqref{eq:algebraic} is advanced with the RK4 scheme and the time step $\Delta t = \text{CFL}\, h_{\min} / \big((2\ell+1)\,\beta_{\max}\big)$, where $h_{\min}$ is the smallest element diameter, $\beta_{\max}$ bounds $|\boldsymbol\beta|$, and $\text{CFL} = 0.1$.
\noindent In this test case, a cellular flow is superposed on a constant drift,
\begin{equation}
    \label{eq:advec_cellular}
    \boldsymbol\beta(\mathbf{x}) =
    \begin{pmatrix} 1/2 \\ 1/10 \end{pmatrix}
    + \begin{pmatrix} \partial_y \psi \\ -\partial_x \psi \end{pmatrix},
    \qquad
    \psi(\mathbf{x}) = \frac{1}{\pi}\sin^2(\pi x)\,\sin^2(\pi y).
\end{equation}
The field is divergence-free by construction; the pulse is centered at $\mathbf{x}_c = (0.35, 0.5)$, off the vortex center, and the final time is again $T = 2$. No closed-form solution is available, so we use this case for a qualitative assessment of Voronoi meshes.
Figure~\ref{fig:sim_advection} shows snapshots of the solution: the drift carries the pulse across the whole domain while the vortex stretches it into a thin spiral.

\subsection{Non-linear reaction-diffusion problem: the Fisher-Kolmogorov equation}
\label{sec:example_FK}
The Fisher-Kolmogorov equation is recovered from the general scalar model~\eqref{eq:strong} by setting $\boldsymbol\beta = \boldsymbol 0$ and choosing the nonlinear reaction term $g(u) = u(u-1)$, yielding: find $u : \Omega \times (0,T] \to \mathbb{R}$ such that
\begin{equation}
\label{eq:FK_model}
\frac{\partial u}{\partial t} - \nabla \cdot (\mu \nabla u) + \alpha\, u(u-1) = f \quad \text{in } \Omega \times (0,T],
\end{equation}
supplemented by suitable boundary and initial conditions as in \eqref{eq:strong}. We discretize the diffusion term as detailed before, and refer the reader to Section~\ref{poisson_example} for the corresponding code notation. We focus here on treating the nonlinear form $\mathcal{G}$, introduced in~\eqref{eq:semidis}, which accounts for the reaction term. Since $g(u_h) = u_h(u_h-1) = u_h^2 - u_h$ is quadratic in $u_h$, a fully implicit treatment of $\mathcal{G}$ would require solving a nonlinear system at each time step. To avoid this, we adopt a semi-implicit linearization, replacing one of the two factors of $u_h^2$ with a known function $w_h$, so that $\mathcal{G}$ splits into a term linear in $u_h$, independent of $w_h$, and a term proportional to the product $w_h u_h$, as follows:
\begin{equation}
\mathcal{G}(u_h,v_h;w_h) = \int_{\mathcal{T}_h}\alpha\, w_h\, u_h\, v_h \, dx
\;-\; \int_{\mathcal{T}_h} \alpha\, u_h\, v_h \, dx.
\end{equation}
Following a semi-implicit treatment, we set $w_h = u_h^\star$, where $u_h^\star$ is a known approximation obtained by extrapolation from the solutions computed at previous time steps. The corresponding matrices read as 
\begin{equation}
    \left[\text{R}\right]_{i,j} = \sum_{K \in \partition}\int_{K} \alpha\, \varphi_j \varphi_i \, dx, \quad
    \left[\text{N}(u_h^\star)\right]_{i,j} = \sum_{K \in \partition} \int_{K} \alpha\, u^\star_h\, \varphi_j \varphi_i \, dx.
\end{equation}
Unlike A and R, which are constant in time and assembled once, $\text{N}(u_h^\star)$ changes at every time step and must be reassembled accordingly. The code counterparts of the related weak forms are summarized in Table~\ref{tab:vulpes_weakforms_FK}.
\begin{table}[htbp]
\caption{Correspondence between the integral terms and their weak-form implementation in \texttt{Vulpes}. Here, \texttt{u\_expr} wraps, through \texttt{fe::FeExpressionFeProjection} applied to the nodes coefficients, the finite element function $u_h^\star$.}
\label{tab:vulpes_weakforms_FK}
\centering
\renewcommand{\arraystretch}{1.5}
\setlength{\tabcolsep}{8pt}
\begin{tabular}{@{\hspace{10pt}} l !{\vrule width 0.3pt} l @{\hspace{10pt}}}
\textbf{Term} & \textbf{\texttt{Vulpes} code} \\
\midrule
$\text{R}$          & \texttt{wf\_reaction = alpha\_expr * u * v} \\
$\text{N}(u_h^\star)$ & \texttt{wf\_nl\_quadratic = alpha\_expr * u\_expr * u * v} \\
\end{tabular}
\end{table}

\subsubsection{Traveling wave on a real brain geometry}
\label{sec:example_FK_brain}
\begin{figure}[h!]
\centering
\includegraphics[width=\textwidth]{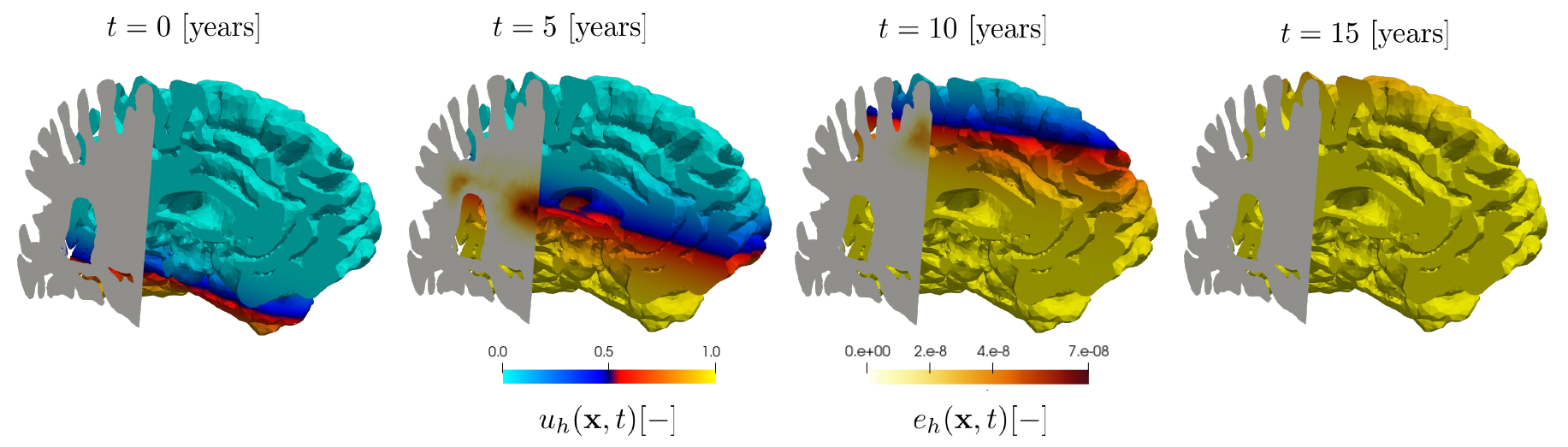}
\caption{Fisher-Kolmogorov traveling wave on the brain mesh: numerical solution $u_h$ at $t = 0, 5, 10, 15\,\mathrm{yr}$ and numerical error $e_h(\textbf{x}, t) = (u_h(\textbf{x}, t) - u(\textbf{x}, t))^2 $.}
\label{fig:FK_brain_wave}
\end{figure}

In this test case, we solve equation~\eqref{eq:FK_model} on a realistic geometry: an agglomerated mesh made of $10\,094$ polyhedral elements of a brain geometry reconstructed from an MRI image, which we show in Figure~\ref{fig:brain_combined}. In this set of experiments, we measure lengths in $\mathrm{mm}$ and times in years.
To assess the solver's accuracy on this geometry, we choose a setting based on the manufactured planar traveling wave of \citet{ABLOWITZ1979835}. The  problem reads as:
\begin{equation}\label{eq:FK_test}
\begin{cases}
\dfrac{\partial u}{\partial t} - \nabla \cdot (\mu \nabla u) - \alpha\, u(1-u) = f & \text{in } \Omega \times (0,T],\\[6pt]
u = g_D & \text{on } \partial\Omega \times (0,T],\\[2pt]
u(\cdot,0) = u_0 & \text{in } \Omega,
\end{cases}
\end{equation}
where the data are defined from the exact solution
\begin{equation}
\label{eq:AZ_wave}
u(\mathbf{x},t) = \left(1 + e^{k z}\right)^{-2}, \qquad z = \mathbf{n}\cdot\mathbf{x} - x_0 - c\,t, \qquad
k = \sqrt{\frac{\alpha}{6\,\mu_{n}}}, \qquad c = 5\sqrt{\frac{\alpha\,\mu_{n}}{6}},
\end{equation}
with $\mu_n = \mathbf{n}^{\mathrm{T}}\mu\,\mathbf{n}$. This function solves~\eqref{eq:FK_model} with $f = 0$ for any constant diffusion tensor $\mu$.
Here, $\mathbf{n}$ is the unit direction of propagation, and $x_0$ is the initial position of the front. We take the initial and Dirichlet boundary data from~\eqref{eq:AZ_wave}.
The semi-discrete system is advanced in time with the Crank-Nicolson scheme, where the reaction term is treated by setting $w_h = u_h^\star$, the finite element function associated with the vector $\mathbf{U}^\star(t^{n+1})$, obtained by second-order extrapolation from the previously computed solutions $\mathbf{U}^n= \mathbf{U}(t^n)$,
\begin{equation*}
\mathbf{U}^\star(t^{n+1}) =
\begin{cases}
\mathbf{U}^0, & n = 0,\\[2pt]
\dfrac{3}{2}\mathbf{U}^n - \dfrac{1}{2}\mathbf{U}^{n-1}, & n \geq 1,
\end{cases}
\end{equation*}
so that a linear system is solved at each time step. 
We consider an anisotropic diffusion tensor $\mu = \mu_{\rm ext}\,\mathbf{I} + \mu_{\rm axn}\,\mathbf{a}\otimes\mathbf{a}$, which combines isotropic extracellular diffusion $\mu_{\rm ext} = 3\,\mathrm{mm^2/yr}$ with an enhanced diffusion $\mu_{\rm axn} = 16\,\mathrm{mm^2/yr}$ along the axonal direction $\mathbf{a} = (0,1,1)/\sqrt{2}$, and we set $\alpha = 1\,\mathrm{yr^{-1}}$. The wave travels from the bottom to the top of the brain along $\mathbf{n} = (0,0,1)$, so the fibers are tilted by $45^\circ$ relative to the propagation direction. We integrate up to $T = 15$\,$\mathrm{yr}$, when the front has reached almost the entire brain.
We discretize the problem with polynomials of degree $p = 4$, for a total of $353\,290$ degrees of freedom. We use the penalty of \citet{cangiani2014hp_DG}, properly scaled by the largest eigenvalue of $\mu$.
In time, we employ the Crank-Nicolson scheme combined with the extrapolation of $u_h^\star$ described above, with time step $\Delta t = 0.05\,\mathrm{yr}$, i.e.\ 300 steps up to the final time $T$. Figure~\ref{fig:FK_brain_wave} shows the numerical solution at $t = 0, 5, 10, 15\,\mathrm{yr}$.  

The front crosses the folded geometry as a planar interface, without spurious oscillations, and agrees with the exact solution. The relative error $\|u_h - u\|_{L^2(\Omega)}/\|u\|_{L^2(\Omega)}$, computed every 10 time steps, remains below $10^{-4}$ throughout the simulation, with a maximum of $9.8\cdot10^{-5}$, and equals $8.3\cdot10^{-6}$ at the final time. The error is concentrated at the front, where the solution has the steepest gradients, as shown on the brain slice in Figure \ref{fig:FK_brain_wave}. For a convergence analysis, we refer to Appendix~\ref{app:fk_convergence}.


\subsection{Vectorial problem: linear elasticity}
\label{sec:example_linear_ela}
In this application, we present a vector-valued problem and analyze the linear elasticity model. 
We next detail the assembly of $\mathscr{A}$, following the same cell-wise reformulation used for the previous scalar cases. For $\mathbf{u}_h, \mathbf{v}_h \in \mathbf{V}_h^\ell$, we defined
\begin{equation*}
    \begin{aligned}
        \mathscr{A}(\mathbf{u}_h, \mathbf{v}_h) &= \underbrace{\int_{\partition} \boldsymbol{\sigma}(\mathbf{u}_h) : \boldsymbol{\varepsilon}(\mathbf{v}_h) \, dx}_{\text{(I)}} \\
        & \quad \underbrace{- \int_{\faces} \averagel \boldsymbol{\sigma}(\mathbf{u}_h) \averager : \jumpl \mathbf{v}_h \jumpr \, ds - \int_{\faces} \averagel \boldsymbol{\sigma (\mathbf{v}_h}) \averager : \jumpl \boldsymbol{\mathbf{u}_h}  \jumpr \, ds}_{\text{(II)}} + \underbrace{\int_{\faces} \gamma_F(\lambda+2\mu) \, \jumpl \mathbf{u}_h \jumpr : \jumpl \mathbf{v}_h \jumpr \, ds }_{\text{(III)}},
    \end{aligned}
\end{equation*} 
where (I) is the element-interior term, (II) represents the face consistency terms, and (III) is the stabilization term, with the penalty function $\gamma_F$ appearing in (III) defined as before. Note that the last term is also scaled by $\lambda+2\mu$, accounting for the local elastic stiffness, consistent with the material-dependent stabilization used in interior penalty DG methods for linear elasticity~\cite{Chung2014}. 
To translate the bilinear form $\mathscr{A}$ into the corresponding code symbolic notation, we perform the algebraic manipulations required to rewrite each term in a form suitable for a cell-wise assembly loop, as done in previous examples; we address the three contributions separately.

\paragraph*{(I) Element-interior contribution.}
Using the constitutive law~\eqref{eq:constitutive_law} and the symmetry of $\boldsymbol{\varepsilon}(\mathbf{v}_h)$, it can be shown that 
\begin{equation*}
    \boldsymbol{\sigma}(\mathbf{u}_h):\boldsymbol{\varepsilon}(\mathbf{v}_h) = 2\mu\,\boldsymbol{\varepsilon}(\mathbf{u}_h):\boldsymbol{\varepsilon}(\mathbf{v}_h) 
    + \lambda\,\mathrm{tr}(\boldsymbol{\varepsilon}(\mathbf{u}_h))\,\mathrm{tr}(\boldsymbol{\varepsilon}(\mathbf{v}_h)),
\end{equation*}
so that, in terms of the basis functions $\{\boldsymbol{\varphi}_i\}$ introduced, the $(i,j)$-th entry of term (I) is given by
\begin{equation}
\label{Ak_volume_ela}
\begin{aligned}
    \left[\text{A}_\text{V}\right]_{i,j}
    &= \sum_{K \in \partition} \int_{K} \boldsymbol{\sigma}(\boldsymbol{\varphi}_j) : \boldsymbol{\varepsilon}(\boldsymbol{\varphi}_i) \, dx \\
    &= \sum_{K \in \partition} \int_{K} \Big(2\mu\,\boldsymbol{\varepsilon}(\boldsymbol{\varphi}_j):\boldsymbol{\varepsilon}(\boldsymbol{\varphi}_i)
    + \lambda\,\mathrm{tr}(\boldsymbol{\varepsilon}(\boldsymbol{\varphi}_j))\,\mathrm{tr}(\boldsymbol{\varepsilon}(\boldsymbol{\varphi}_i))\Big)\,dx.
\end{aligned}
\end{equation}

\paragraph*{(II) Consistency terms.}
We focus only on the first term since the second one can be derived accordingly. 
Following the same notation introduced in previous examples for neighboring elements, the average and jump operators then expand as
\begin{equation*}
    \averagel \boldsymbol{\sigma}(\mathbf{u}_h) \averager 
    = \tfrac{1}{2}\big(\boldsymbol{\sigma}(\mathbf{u}_h^+) + \boldsymbol{\sigma}(\mathbf{u}_h^-)\big), 
    \qquad
    \jumpl \mathbf{v}_h \jumpr = \mathbf{v}_h^+ \otimes_S \mathbf{n}^+ + \mathbf{v}_h^- \otimes_S \mathbf{n}^-,
\end{equation*}
where $\otimes_S$ denotes the symmetric outer product, $\mathbf{a}\otimes_S\mathbf{b} = \frac12(\mathbf{a}\otimes\mathbf{b}+\mathbf{b}\otimes\mathbf{a})$. Since $\boldsymbol{\sigma}(\mathbf{u}_h)$ is symmetric,
$\boldsymbol{\sigma}(\mathbf{u}_h):(\mathbf{b}\otimes\mathbf{n}) = \boldsymbol{\sigma}(\mathbf{u}_h):(\mathbf{b}\otimes_S\mathbf{n})$ for any vector $\mathbf{b}$.
Expanding the contraction and using the constitutive law~\eqref{eq:constitutive_law}, one term reads
\begin{equation*}
    \boldsymbol{\sigma}(\mathbf{u}_h) : (\mathbf{v}_h \otimes_S \mathbf{n}) 
    = 2\mu\,\boldsymbol{\varepsilon}(\mathbf{u}_h):(\mathbf{v}_h\otimes\mathbf{n}) 
    + \lambda\,\mathrm{tr}(\boldsymbol{\varepsilon}(\mathbf{u}_h))\,(\mathbf{v}_h\cdot\mathbf{n}),
\end{equation*}
with the remaining terms treated analogously. Collecting the self and neighbor contributions as in Section~\ref{poisson_example}, term (II) read as
\begin{equation}
\label{eq:ITn_ela}
\begin{aligned}
    \left[\text{A}_{\text{IT}}\right]_{i,j} &= \sum_{\substack{F \in \facesinternal \\ F \subseteq \partial K^+}} \int_{F} - \tfrac{1}{2}\Big(2\mu\,\boldsymbol{\varepsilon}(\boldsymbol{\varphi}_j^+):(\boldsymbol{\varphi}_i^+\otimes\mathbf{n^+})
    + \lambda\,\mathrm{tr}(\boldsymbol{\varepsilon}(\boldsymbol{\varphi}_j^+))\,(\boldsymbol{\varphi}_i^+\cdot\mathbf{n^+})\Big)\, ds, \\
    \left[\text{A}_{\text{ITn}}\right]_{i,j} &= \sum_{\substack{F \in \facesinternal \\ F \subseteq \partial K^+}} \int_{F} \tfrac{1}{2}\Big(2\mu\,\boldsymbol{\varepsilon}(\boldsymbol{\varphi}_j^+):(\boldsymbol{\varphi}_i^-\otimes\mathbf{n^+})
    + \lambda\,\mathrm{tr}(\boldsymbol{\varepsilon}(\boldsymbol{\varphi}_j^+))\,(\boldsymbol{\varphi}_i^-\cdot\mathbf{n^+})\Big)\, ds.
\end{aligned}
\end{equation}
To complete the contribution of term (II), the corresponding transposed terms must also be included in the assembly, accounting for the symmetrization introduced by the second consistency term in $\mathscr{A}$.

\paragraph*{(III) Stabilization term.}
On a face $F$ shared by $K^+$ and $K^-$, the contraction $\jumpl \mathbf{u}_h \jumpr : \jumpl \mathbf{v}_h \jumpr$ can be expanded using the symmetric outer product and $\mathbf{n}=\mathbf{n}^+=-\mathbf{n}^-$ as
\begin{equation*}
\begin{aligned}
\jumpl \mathbf{u}_h \jumpr : \jumpl \mathbf{v}_h \jumpr
= \frac12 \Big[&
\mathbf{u}_h^+\cdot\mathbf{v}_h^+
-\mathbf{u}_h^+\cdot\mathbf{v}_h^-
-\mathbf{u}_h^-\cdot\mathbf{v}_h^+
+\mathbf{u}_h^-\cdot\mathbf{v}_h^-\\
&+((\mathbf{u}_h^+-\mathbf{u}_h^-)\cdot\mathbf{n})
((\mathbf{v}_h^+-\mathbf{v}_h^-)\cdot\mathbf{n})
\Big].
\end{aligned}
\end{equation*}
Collecting the self and neighbor contributions, from the term (III) we obtain
\begin{equation}
\label{eq:S_ela}
\begin{aligned}
    \left[\text{A}_{\text{S}}\right]_{i,j} &= \sum_{\substack{F \in \facesinternal \\ F \subseteq \partial K^+}} \int_{F} \frac{\gamma_F(\lambda+2\mu)}{2}\left[\boldsymbol{\varphi}_j^+\cdot\boldsymbol{\varphi}_i^+ + (\boldsymbol{\varphi}_j^+\cdot\mathbf{n}^+)(\boldsymbol{\varphi}_i^+\cdot\mathbf{n}^+)\right]\,ds,\\
    \left[\text{A}_{\text{Sn}}\right]_{i,j} &= -\sum_{\substack{F \in \facesinternal \\ F \subseteq \partial K^+}} \int_{F} \frac{\gamma_F(\lambda+2\mu)}{2}\left[\boldsymbol{\varphi}_j^+\cdot\boldsymbol{\varphi}_i^- + (\boldsymbol{\varphi}_j^+\cdot\mathbf{n}^+)(\boldsymbol{\varphi}_i^-\cdot\mathbf{n}^+)\right]\,ds.
\end{aligned}
\end{equation}
\noindent All the \texttt{Vulpes} expression corresponding to the three terms are collected in Table~\ref{tab:vulpes_weakforms_ela}.
\begin{footnotesize}
\begin{table}[htbp]
\caption{Correspondence between the integral terms and their weak-form implementation in \texttt{Vulpes} for the elasticity problem. Note that \texttt{gamma} corresponds to $\gamma_F(\lambda+2\mu)/2$.}
\label{tab:vulpes_weakforms_ela}
\centering
\renewcommand{\arraystretch}{1.5}
\setlength{\tabcolsep}{8pt}
\begin{tabular}{@{\hspace{10pt}} l !{\vrule width 0.3pt} l @{\hspace{10pt}}}
\textbf{Term} & \textbf{\texttt{Vulpes} code} \\
\midrule
$\text{A}_\text{V}$ & \texttt{wf\_stiff = twice\_mu * fe::inner(fe::symgrad(u), fe::symgrad(v))} \\
 & \texttt{\hphantom{wf\_stiff = }+ lambda * (fe::trsymgrad(u) * fe::trsymgrad(v))} \\
$\text{A}_{\text{IT}}$ & \texttt{wf\_IT = bc * (twice\_mu * fe::inner(fe::symgrad(u), fe::outer(v, n))} \\
& \texttt{\hphantom{wf\_IT = bc }+ lambda * (fe::trsymgrad(u) * fe::inner(v, n)))} \\
$\text{A}_{\text{ITn}}$ & \texttt{wf\_ITn = half * (twice\_mu * fe::inner(fe::symgrad(u), fe::outer(fe::neigh(v), n))} \\
& \texttt{\hphantom{wf\_ITn = ha}+ lambda * (fe::trsymgrad(u) * fe::inner(fe::neigh(v), n)))} \\
$\text{A}_{\text{S}}$ & \texttt{wf\_S = gamma * (fe::inner(u, v) + fe::inner(u, n) * fe::inner(v, n))} \\
$\text{A}_{\text{Sn}}$ & \texttt{wf\_Sn = -(gamma * (fe::inner(u, fe::neigh(v)) + fe::inner(u, n) * fe::inner(fe::neigh(v), n)))} \\
\end{tabular}
\end{table}
\end{footnotesize}
\subsubsection{Heterogeneous shear test on an agglomerated polyhedral cube}
\begin{figure}[!h]
    \centering
    \includegraphics[width=\textwidth]{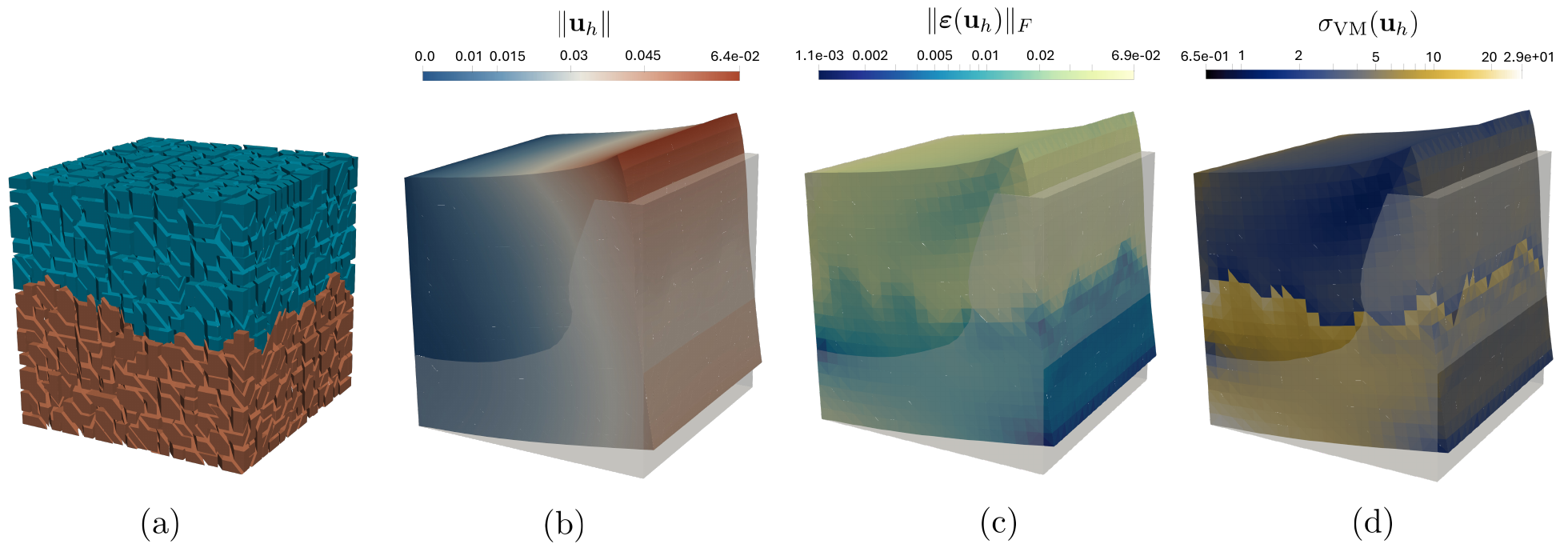}
    \caption{(a) Undeformed mesh with $2017$ polyhedral elements and material distribution: blue soft material ($E_0=100$) and orange stiff material ($E_1=1000$). (b) Displacement magnitude $\|\mathbf{u}_h\|$.     (c) Frobenius norm of the infinitesimal strain tensor $\|\boldsymbol{\varepsilon}(\mathbf{u}_h)\|_F$. (d) Von Mises equivalent stress $\sigma_{\mathrm{VM}}(\mathbf{u}_h)$. The deformed configurations are shown with a translucent representation of the undeformed geometry for reference. The numerical solution is computed using polynomial degree $\ell=3$.}
    \label{fig:heterogeneous_elasticity}
\end{figure}

In this test case, we consider problem~\eqref{eq:strong_ela}, and we simulate a heterogeneous shear test on the unit cube $\Omega=(0,1)^3$, partitioned into two subdomains $\Omega_0$ and $\Omega_1$ occupied by isotropic linear elastic materials with different mechanical properties. The two materials have Young's moduli $E_0=100$ and $E_1=1000$ and a common Poisson's ratio $\nu=0.3$, corresponding to a tenfold contrast in elastic stiffness. The associated Lam\'e parameters are given by
\begin{equation}
    \mu_m = \frac{E_i}{2(1+\nu)}, \qquad
    \lambda_m = \frac{E_i\nu}{(1+\nu)(1-2\nu)},
    \qquad m=0,1.
\end{equation}
The cube is clamped on the face $x=0$, where homogeneous Dirichlet conditions are prescribed, and subjected to a uniform tangential traction $T\mathbf{e}_z$ with $T>0$, corresponding to a non-homogeneous Neumann condition on the opposite face $x=1$. The remaining four faces satisfy homogeneous Neumann conditions, as they are traction-free. The body force is set to $\mathbf{f}=\mathbf{0}$. The SIP formulation is extended accordingly, restricting Dirichlet terms to the clamped face and incorporating the prescribed Neumann traction. The applied load induces a shear-driven deformation, accompanied by bending due to the constrained boundary. The contrast in material stiffness introduces a non-uniform mechanical response across the heterogeneous domain.
Figure~\ref{fig:heterogeneous_elasticity} illustrates the material distribution and the computed mechanical response. 
In addition to the displacement magnitude and the Frobenius norm of the infinitesimal strain tensor, we report the von Mises equivalent stress, defined as 
\begin{equation}
    \sigma_{\mathrm{VM}}(\mathbf{u}_h)
    =  \sqrt{\frac{3}{2}\,\mathbf{s}_h:\mathbf{s}_h},
    \quad
    \mathbf{s}_h
    =
    \boldsymbol{\sigma}(\mathbf{u}_h)
    - \frac{1}{3}
    \operatorname{tr}\bigl(
    \boldsymbol{\sigma}(\mathbf{u}_h)\bigr)\mathbf{I}.
\end{equation}
The displacement field shows the overall deformation induced by the tangential load, while the strain and stress distributions reveal the influence of material heterogeneity. In particular, the softer material accommodates larger local strains, whereas higher equivalent stresses arise in the material with higher Young's modulus. The irregular interface further contributes to the spatial variation of these quantities. See Appendix~\ref{app:linear_ela_conv} for the corresponding convergence study.


\section{Conclusions}
\label{sec:conclusion}
We have presented \texttt{Vulpes}, a parallel and efficient open-source C\texttt{++} library for the numerical approximation of PDEs using high-order PolyDG methods on general polytopal meshes, in two and three space dimensions. We describe the library's overall architecture, from the symbolic framework used to express weak forms in notation close to their mathematical formulation to two complementary integration strategies, sub-tessellation and quadrature-free, that \texttt{Vulpes} combines to balance computational efficiency. The library's capabilities are illustrated through a suite of benchmarks spanning scalar and vector-valued, stationary and time-dependent linear and non-linear problems, verifying the expected convergence rates and the geometric flexibility of the PolyDG framework on agglomerated and strongly irregular meshes. 
Computational efficiency and scalability, achieved by exploiting distributed-memory parallelism and a native C\texttt{++} implementation, are demonstrated by scaling tests, making \texttt{Vulpes} suitable for targeting large-scale, realistic three-dimensional simulations.
Possible future developments include the extension of the library to multi-physics applications and GPU portability.

\section*{Acknowledgements}
We acknowledge the agreement \texttt{pMI25\_DMAT} between CINECA and the
Department of Mathematics, Politecnico di Milano, for the availability of
high-performance computing resources on CINECA's cluster Galileo100.
The brain geometry employed in this work was obtained from the Gonzo
dataset~\cite{riseth2026brain}, made publicly available by J.~N. Riseth,
T.~Koch, S.~L. Lian, T.~H. Stor{\aa}s, L.~T. Zikatanov, L.~M. Valnes,
K.~Nordengen, and K.-A. Mardal.
During the preparation of this work, the authors used Anthropic and OpenAI
models to assist with manuscript editing, verifying cross-references, and
reviewing implementation details against the source code. The authors
reviewed and edited the resulting content as needed and take full
responsibility for the publication.

\section*{Funding}
This work received funding from the European Union (ERC SyG, NEMESIS,
project number 101115663). Views and opinions expressed are, however, those
of the authors only and do not necessarily reflect those of the European
Union or the European Research Council Executive Agency. Neither the
European Union nor the granting authority can be held responsible for
them. PSP has been partially funded by the S\~ao Paulo Research Foundation
(FAPESP) [grants 2021/06176-0, 2025/02678-1] and by the Brazilian National
Council for Scientific and Technological Development (CNPq)
[grant 301553/2026-2]. FD has been partially funded by the National
Recovery and Resilience Plan (NRRP), Mission 4, Component 2, Investment 1.2,
funded by the European Union. The present research is part of the
activities of the Dipartimento di Eccellenza 2023--2027 grant, funded by
MUR. PFA, NDM, IF, IM, and SP are members of INdAM-GNCS.

\bibliographystyle{abbrvnat}
\bibliography{reference}

\appendix

\section{Verification tests: convergence results}
\label{sec:appendix_convergence}
In this appendix, we present convergence studies that support the numerical results in Section~\ref{sec:examples}. For each test case, we consider a problem with a known exact solution and compute the discretization errors on sequences of successively refined meshes for different polynomial degrees $\ell$. The aim is to demonstrate the expected convergence rates.
\subsection{Advection model}
\label{app:conver_adv}
\begin{figure}[h]
    \centering
    \includegraphics[width=1\textwidth]{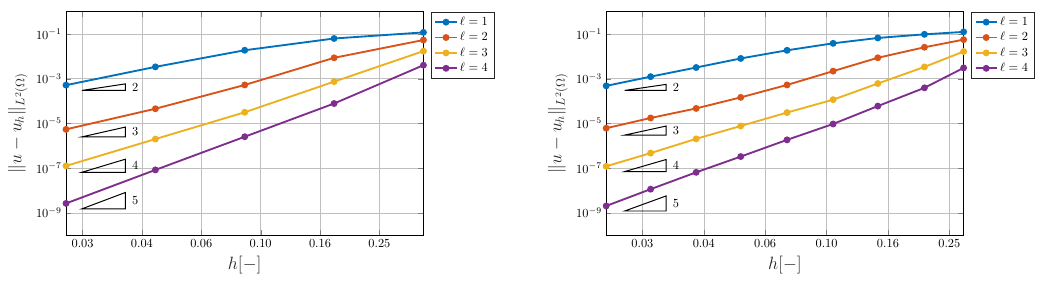}
    \caption{Computed errors in the $L^2$-norm on triangular meshes (left) and Voronoi meshes (right) versus the mesh-size $h$.}
    \label{fig:convergence_adv}
\end{figure}

We consider problem~\eqref{eq:strong_advection} in the setting of Section~\ref{sec:advection_example}, so on $\Omega=(0,1)^2$ with periodic boundary conditions, $f=0$, and initial datum given by the pulse~\eqref{eq:advec_pulse}, here centered at $\mathbf{x}_c = (1/2, 1/2)$. We set the constant transport field $\boldsymbol\beta = (1, 1/2)$, so that the exact solution is $u(\mathbf{x},t) = u_0(\mathbf{x} - \boldsymbol\beta t)$, extended periodically, which returns to $u_0$ at the final time $T=2$.
We perform the convergence analysis on two sequences of periodic meshes: five structured triangular meshes with $2n^2$ elements, $n = 4\cdot 2^i$, $i = 0,\dots,4$, and nine Voronoi meshes with $20\cdot 2^i$ polygonal elements, $i = 0,\dots,8$. We measure errors in the $L^2$ norm at the final time, and convergence results are shown in Figure~\ref{fig:convergence_adv}. The rates on Voronoi meshes match those on triangles, and the optimal rate is preserved down to errors of order $10^{-8}$ for $\ell = 4$, confirming that, with the chosen CFL, the time discretization error is negligible compared to the spatial error.
\subsection{Fisher-Kolmogorov model}
\label{app:fk_convergence}
\begin{figure}[h]
    \centering
    \includegraphics[width=1\textwidth]{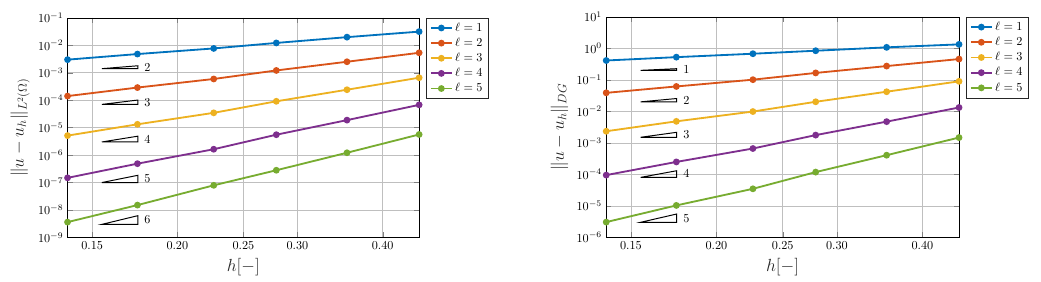}
    \caption{Computed errors in the $L^2$-norm (left) and DG-norm (right) versus the mesh-size $h$.}
    \label{fig:convergence_fk}
\end{figure}

We solve problem~\eqref{eq:FK_model} on $\Omega = (0,1)^3$ with isotropic diffusion $\mathbf{D} = \mathbf{I}$, reaction coefficient $\alpha = 1$ and Dirichlet boundary conditions. 
The data $f\colon \Omega \times (0,T] \to \mathbb{R}$, $g_D\colon \partial\Omega \times (0,T] \to \mathbb{R}$ and $u_0\colon \Omega \to \mathbb{R}$ are chosen such that the exact solution is $u(\mathbf{x},t) = \bigl(\sin(\pi x)\sin(\pi y)\sin(\pi z)\bigr)\, e^{-t}.$
We take $\Delta t = 10^{-9}$ and $T = 10^{-8}$, so the time discretization error is negligible compared with the spatial error. The polynomial degree is uniform, $\ell = 1,\dots,5$.
The convergence analysis spans a sequence of six successively finer Voronoi meshes. We measure errors at the final time in the $L^2$ and DG norms. Figure~\ref{fig:convergence_fk} shows the computed errors measured in the $L^2$ and DG norms. The $L^2$ and DG errors go to zero with the optimal rates of orders $\ell+1$ and $\ell$, respectively, showing that the semi-implicit treatment of the nonlinear term does not affect the accuracy of the spatial discretization.

\subsection{Vector-valued problem: Linear elasticity}
\label{app:linear_ela_conv}
\begin{figure}[h]
    \centering
    \includegraphics[width=1\textwidth]{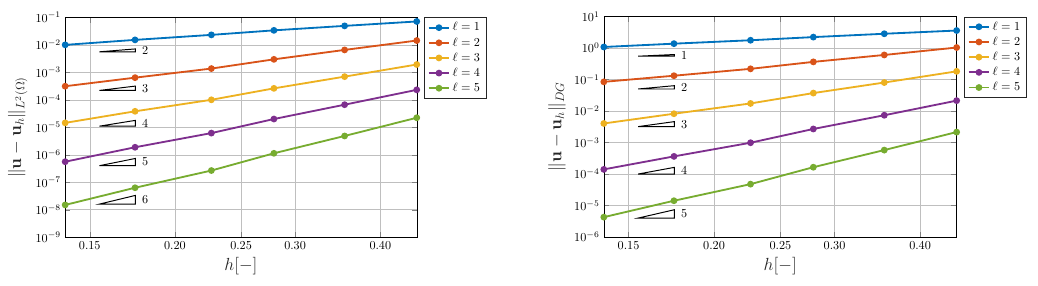}
    \caption{Computed errors in the $L^2$ norm (left) and DG norm (right) versus the mesh size $h$ for the three-dimensional linear elasticity problem on Voronoi polyhedral meshes, with polynomial degrees $\ell=1,\ldots,5$. Reference slopes indicate the expected convergence orders.}
    \label{fig:conv_lin_ela}
\end{figure}

We consider the linear elasticity problem~\ref{eq:strong_ela} on the cubic domain $\Omega=(0,1)^3$, with constant Lam\'e parameters $\lambda=\mu=1$ and the manufactured exact solution: 
\begin{equation}
\label{eq:exact_sol_elasticity}
\mathbf{u}(x,y,z)=
\big[\cos(\pi x)\sin(\pi y)\sin(\pi z),\;
\sin(\pi x)\cos(\pi y)\sin(\pi z),\;
\sin(\pi x)\sin(\pi y)\cos(\pi z)\big]^{\mathrm{T}}.
\end{equation}
The forcing term and Dirichlet boundary data are prescribed according to the exact solution. The convergence study is performed for polynomial degrees $\ell=1,\ldots,5$ on a sequence of Voronoi polyhedral meshes belonging to the same family as those illustrated in Figure~\ref{fig:cubesvulpespoly}, with 64, 128, 256, 512, 1024, and 2048 elements, corresponding to mesh sizes $h\approx 0.452,\,0.355,\,0.279,\,0.226,\,0.175,\,0.138$.
The results reported in Figure~\ref{fig:conv_lin_ela} exhibit the expected convergence behavior, with rates of approximately $\ell+1$ in the $L^2$ norm and $\ell$ in the DG norm, confirming the accuracy of the vector-valued PolyDG discretization on general polyhedral meshes.

\section{Sub-tessellation integration algorithm}
\label{sec:simplexify}
We report the pseudocode of the sub-tessellation algorithm introduced in Section~\ref{sec:vulpesLibrary}. Algorithm~\ref{alg:simplexify} outlines how each polytopal element is split into simplices and how the local contributions computed on each sub-simplex are assembled into the global matrix.
\begin{algorithm}[h!]
\caption{Sub-Tessellation Assembly of a Weak Form on $\mathcal{T}_h$}
\label{alg:simplexify}
\begin{algorithmic}[1]
\State Cache a quadrature rule on the reference element, for volume and face integrals (\texttt{QuadratureLibrary})
\For{every element $K \in \mathcal{T}_h$}
    \State Map $K$ to the bounding-box reference frame in which the finite element basis is defined
    \State Subdivide $K$ into simplices $\{\tau_\ell\}$ within this reference frame (\texttt{Simplexify}), reusing it if already a simplex
    \For{each simplex $\tau_\ell$}
        \State Map the reference quadrature nodes to $\tau_\ell$ via an affine transformation, and rescale the weights 
        \State Evaluate the finite element basis at the mapped nodes
        \State Transform nodes, weights, and gradients to physical coordinates via $F_K$, as required by weak forms
        \State Accumulate the weighted contributions into the local matrix
    \EndFor
    \For{each face $F \subset \partial K$}
        \State Determine the neighboring element, if $F$ is not on $\partial\Omega$
        \State Retrieve the sub-simplices of $F$, obtained as a byproduct of the volume subdivision
        \State Map, evaluate, and transform to physical coordinates on each sub-simplex (Nanson scaling factor)
        \If{$F$ has a neighbor}
            \State Repeat the evaluation on the neighboring element via a composed transformation
        \EndIf
        \State Accumulate the weighted contributions into the local matrix
    \EndFor
\EndFor
\State Assemble the global matrix from the local contributions of every $K \in \mathcal{T}_h$
\end{algorithmic}
\end{algorithm}

\end{document}